 \documentclass[11pt,letterpaper]{amsart}

 \usepackage{txfonts} 

  \usepackage[colorlinks,linkcolor=blue,citecolor=blue]{hyperref}

 \theoremstyle{plain}

\newtheorem{theorem}{Theorem}[section]
\newtheorem{lemma}[theorem]{Lemma}

\theoremstyle{definition}
\newtheorem{definition}[theorem]{Definition}

\newtheorem{corollary}[theorem]{Corollary}
\newtheorem{proposition}[theorem]{Proposition}

 \newcommand\dd{\mathrm{d}}
 
\theoremstyle{remark}
\newtheorem{remark}[theorem]{Remark}

\numberwithin{equation}{section}

\begin{document}

\title[The Dirichlet problem for dHYM equation]
 {On the Dirichlet problem for  deformed Hermitian-Yang-Mills equations}

 
 \author{Rirong Yuan}
 \address{School of Mathematics, South China University of Technology, Guangzhou 510641, China}
 \email{yuanrr@scut.edu.cn}



\dedicatory{}

\begin{abstract}  
	
In this paper, we study the Dirichlet problem for deformed Hermitian-Yang-Mills equations in the critical and supercritical regimes. We establish several existence results under suitable assumptions.
	
\end{abstract}

\maketitle


  
  \section{Introduction}
  \label{sec1-introduction}

Let $(\bar M^n,\omega)$ be a compact Hermitian manifold with smooth boundary $\partial M$ of complex dimension $n\geq 2$, and let $\omega=\sqrt{-1}g_{i\bar j} \, \dd z^i \wedge \dd\bar z^j$ be the K\"ahler form. Here $\bar M=M\bigcup \partial M$, and $M$ denotes the interior. 
Let $\chi$ be a smooth real $(1,1)$-form, and denote 
$
\chi_u:=\chi+\sqrt{-1}\partial\overline{\partial} u
$
for $u\in C^2(\bar M)$. 

In  \cite{Harvey-Lawson-Acta1982},
  Harvey-Lawson  introduced the   special Lagrangian  equation
\begin{equation}
	\label{real-SL1}
	\sum_{i=1}^n\arctan\lambda_i[D^2u]=\Theta,  
	\end{equation} 
where $\lambda(D^2u)$ is an $n$-tuple of eigenvalues of $D^2u$,
in an attempt to  study the special Lagrangian graph $(x,Du(x))\subset \mathbb{R}^{2n}$.
In the context of mirror symmetry, a natural analogue of this equation, which was introduced by Leung-Yau-Zaslow \cite{LYZ-2000},  
is the deformed Hermitian-Yang-Mills (dHYM) equation, 
\begin{equation}
	\label{dHYM-equ1}
	\begin{aligned}
		\mathfrak{Im} \big(\omega+\sqrt{-1}\chi_u \big)^n =\tan (\hat{\theta}) \cdot \mathfrak{Re} \big(\omega+\sqrt{-1}\chi_u \big)^n, \quad \hat{\theta}\in (-{\pi}/{2},  {\pi}/{2}). \nonumber
	\end{aligned}
\end{equation}      
The  equation   can also be regarded as in the form
\begin{equation}	\label{dHYM-equ3}
	\sum_{j=1}^n \arctan\lambda_j[\chi_u]=\theta,  
\end{equation}
where $\theta$ is a constant, and $\lambda[\chi_u]$ is an $n$-tuple of eigenvalues of $\chi_u$ with respect to $\omega$. We say that  \eqref{dHYM-equ3} is   {\em hypercritical}     if $\theta \in ((n-1)\frac{\pi}{2}, n\frac{\pi}{2})$ and  {\em supercritical}   if $\theta \in ( (n-2)\frac{\pi}{2}, n\frac{\pi}{2})$. 	
Meanwhile, it is called the {\em critical} dHYM equation
if  $\theta=(n-2)\frac{\pi}{2}.$

The dHYM equation  can be viewed as a  special case of 
Hessian type equations 
\begin{equation}
	\label{main-equ2-Hessian}
	\begin{aligned}
	F(\chi_u):=	f(\lambda[\chi_u])=\psi,
	\end{aligned}
\end{equation}
where   
  $f$ is a smooth and symmetric function   defined on   $\Gamma$ 
satisfying
\begin{equation}
	\label{elliptic}
	\begin{aligned}
		f_i(\lambda):=\frac{\partial f(\lambda)}{\partial\lambda_i}>0
		\quad  \textrm{ in } \Gamma,  \nonumber
	\end{aligned}
\end{equation}
where  $\Gamma$ is an open symmetric convex subset in $\mathbb{R}^n$ with   $	\Gamma+\Gamma_n\subseteq \Gamma$, and
$\Gamma_n$ is the positive orthant of $\mathbb{R}^n$.
The study of this type of equations 
was initiated by Caffarelli-Nirenberg-Spruck
 \cite{CNS3}, in which  $\Gamma$ is further assumed to a cone with vertex at origin.

The dHYM equation has attracted considerable attention in recent years due to its deep connections to mirror symmetry, Bridgeland stability conditions, and the geometry of special Lagrangian submanifolds; we refer to the surveys \cite{Collins2022Shi-Survey,CollinsXieYau2018Survey}.
For these reasons,
the dHYM equation  has been extensively studied in many existing works  \cite{Collins-Jacob-Yau2020,Collins-Yau2021,ChenG-2021,Chu-Lee-Takahashi2024,Fu-Yau-Zhang1-2024,HuangZhangZhang2022dHYM,LinCM-2023Adv,LinCM-arXiv23,Pingali2022SLPhase,Schlitzer2021Stoppa,SunW2024} 
and references therein. However, all these results are confined to closed manifolds (compact without boundary). 
To the best of our knowledge, the existing results for the Dirichlet problem on complex manifolds with boundary, particularly in the critical phase case, remain largely unexplored.
 This gap serves as the primary motivation for the present paper.

In this paper, we consider
the Dirichlet problem
\begin{equation}
	\label{Dirichlet-problem1}
	\begin{aligned}
		\sum_{j=1}^n  \arctan \lambda_j[\chi_u] = \psi \textrm{ in } \bar M, \quad 
		u=\varphi \mbox{ on } \partial M,
	\end{aligned}
\end{equation} 
with special emphasis on the critical case
\begin{equation}
	\label{Dirichlet-problem2-critical}
	\begin{aligned}
		\sum_{j=1}^n  \arctan \lambda_j[\chi_u] =(n-2)\frac{\pi}{2} \textrm{ in } \bar M, \quad u=\varphi \textrm{ on } \partial M.
	\end{aligned}
\end{equation}  
When $n=2$, the critical phase dHYM equation is a Poisson equation.  
In order to solve \eqref{Dirichlet-problem1} in the supercritical or critical phase case, by the  boundary $C^{2,\alpha}$-estimate (cf. 
\cite{Lian2020Zhang}) without concavity assumption on operators and
  the interior $C^{2,\alpha}$-estimate   for a fully nonlinear elliptic equation with convex level set (\cite{Caffarelli2000Yuan}),
 it is necessary   to establish a complex Hessian estimate
\begin{equation}
	\label{Hessian-estimate1}
	\begin{aligned}
		\sup_M|\partial\overline{\partial} u|\leq C. 
	\end{aligned}
\end{equation}
In general, such an {\em a prior} estimate relies heavily on 
the subsolution assumption.
\begin{definition}
	[Subsolution]
	We say that $\underline{u}\in C^2(\bar M)$ is a subsolution to \eqref{Dirichlet-problem1}, 
	if \begin{equation}
		\label{subsolution1-Dirichlet}
		\begin{aligned}
			\sum_{j=1}^n  \arctan \lambda_j[\chi_{\underline{u}}] \geq \psi \textrm{ in } \bar M, \quad 
			\underline{u}=\varphi \mbox{ on } \partial M.
		\end{aligned}
	\end{equation}
	Furthermore, we call $\underline{u}$ a strict subsolution, if in addition there holds
\begin{equation}
	\label{subsolution1-stric-Dirichlet}
	\begin{aligned}
		\sum_{j=1}^n  \arctan \lambda_j[\chi_{\underline{u}}] > \psi \textrm{ in } \bar M, \quad 
		\underline{u}=\varphi \mbox{ on } \partial M.
		\end{aligned}
\end{equation}
\end{definition}

When $M=\Omega\subsetneq \mathbb{C}^n$
a smooth bounded domain, the Dirichlet problem
for the {\em supercritical} phase dHYM equation was solved by Collins-Picard-Wu \cite{Collins-Picard-Wu2017}, 
in which they observed that this  supercritical phase dHYM  equation can be transformed into a concave equation (\cite[Lemma 2.2]{Collins-Picard-Wu2017}, see also Lemma \ref{lemma1-Collins-Picard-Wu}).
However, on curved Hermitian manifolds, the solvability 
is still open owing to the absence of gradient estimate, and, in the critical phase case, the  second-order  estimate near boundary.

As far as one is aware, the direct gradient estimate is still  widely open in the theory of complex fully nonlinear equations, except in  
fairly restrictive cases which among other
complex Monge-Amp\`ere equation
\cite{Blocki09gradient,Guan2010Li,Hanani1996}, 
$J$-equation \cite{Guan2013Li},  inverse $\sigma_k$ equation \cite{Guan2015Sun},  hypercritical  phase dHYM equation \cite{yuan2018CJM}, and some other 
equations \cite{yuan2018CJM,yuan2021cvpde,ZhangXW}. 

In this paper, we employ the Bernstein method to extend the gradient estimate for the dHYM equation, as noted in \cite[Remark 1.7]{yuan2018CJM}, from the hypercritical phase to the supercritical case. This also gives  
a direct 
proof of  Collins-Jacob-Yau's \cite{Collins-Jacob-Yau2020} gradient estimate on closed K\"ahler manifolds. 
On the other hand, using the concavity  of  $\tilde{f}(\lambda)=-e^{-A\sum_{j=1}^n\arctan \lambda_j}$ in the supercritical phase case (Lemma \ref{lemma1-Collins-Picard-Wu}), 
 similar to \cite{yuan2021cvpde}
 one can derive  second-order boundary estimates. 
The proof is somewhat standard, using the techniques developed in  \cite{Guan1993Spruck,Guan1994The,Guan1998The,Guan12a,Trudinger95}.
Based on these estimates, we can solve the Dirichlet problem in the `supercritical phase' case 
\begin{equation}
	\label{supercriticalphase-2}
	(n-2)\frac{\pi}{2}<\psi (x) <n\frac{\pi}{2} \quad  \textrm{ for all } x\in \bar M. 
\end{equation}

\begin{theorem}
	\label{thm1-existence-supercritical}
	 Let $\varphi\in C^\infty(\partial M)$.  Given a function $\psi\in C^\infty(\bar M)$ satisfying \eqref{supercriticalphase-2}, we
	further assume that there is a subsolution $\underline{u}\in C^2(\bar M)$ defined as in \eqref{subsolution1-Dirichlet}. 
	Then the Dirichlet problem \eqref{Dirichlet-problem1} admits a unique smooth  solution $u\in C^\infty( \bar M)$.
	
\end{theorem}

 The problem is much  complicated in the critical case, due to the absence of concavity of the operator. It is highly challenging to extend the  gradient estimate and boundary estimates to the Dirichlet problem for the critical phase 
 dHYM equation.
 
  When $(M,\omega)$ is a K\"{a}hler manifold of nonnegative orthogonal bisectional curvature, we can derive the gradient estimate directly; see Theorem \ref{kahler2-critical}. This curvature assumption was also used by \cite{yuan2021cvpde} to study Hessian equations. However, the proof is limited to this specific manifold. Fortunately, the blow-up argument provides another approach to establishing gradient estimates, as demonstrated by Dinew-Kolodziej \cite{Dinew2017Kolo} for the complex $k$-Hessian equation, building on their Liouville-type theorem and the second-order estimate of Hou-Ma-Wu \cite{HouMaWu2010} of the form
  \begin{equation}
  	\label{estimate-quantitative}
  	\begin{aligned} 	
  		\sup_{M} |\partial\overline{\partial} u| \leq  C\big(1+\sup_M|\nabla u| ^2\big).  
  	\end{aligned} 
  \end{equation}  
  The blow-up argument was further extended by Sz\'ekelyhidi \cite{Gabor} to more general equations \eqref{main-equ2-Hessian} satisfying a certain structure condition, which was subsequently removed by \cite{yuan-AnnPDE} via a new criterion of limiting functions obtained from the standard blow-up procedure. However, it seems that the dHYM equation with supercritical or critical phase does not fall into the framework of \cite{Gabor,yuan-AnnPDE}, in which $\Gamma$ is assumed to be a cone that plays a vital role in the blow-up analysis therein.
 
 In the supercritical phase case, Collins-Jacob-Yau \cite{Collins-Jacob-Yau2020} proposed a blow-up analysis to derive the gradient estimate on closed K\"{a}hler manifolds. Unfortunately, their blow-up argument does not work for the critical dHYM equation, as it relies crucially upon the fact that each $\lambda_i > -\cot(\delta_0) > -\infty$, which requires the supercritical phase assumption. Very recently, by establishing a Liouville-type theorem for the equation $\sigma_n+\sigma_{n-1}=0$, Fu-Yau-Zhang \cite{Fu-Yau-Zhang2-2026} further developed a blow-up analysis to prove the gradient estimate, thereby solving the critical dHYM equation on closed K\"{a}hler manifolds under the existence assumption of a $\mathcal{C}$-subsolution. 
 
 For the Dirichlet problem, as treated in \cite{Chen} for the complex Monge-Ampere equation, it is necessary to derive a boundary estimate of the form
 \begin{equation}
 	\label{bdry-estimate2-quantitative}
 	\begin{aligned} 	
 		\sup_{\partial M} |\partial\overline{\partial} u| \leq  C\big(1+\sup_M|\nabla u| ^2\big).  
 	\end{aligned}
 \end{equation}
 See also \cite{Boucksom2012,Collins2019Picard,Phong-Sturm2010,Qiu2017Yuan,yuan2019,yuan2020PAMQ,yuan2017,yuan-AnnPDE} for some extensions. Nevertheless, even in the hypercritical phase case, such a quantitative boundary estimate remains open. 
 
 In fact, in the critical phase case, both the gradient estimate and the boundary estimate are extremely difficult to obtain due to the lack of concavity. Even if a gradient estimate is available, the absence of concavity of the equation prevents us from establishing the double normal boundary estimate by standard methods, which originate  from Trudinger \cite{Trudinger95} and have since been developed further. 
 

In this paper, we establish the quantitative boundary estimate  \eqref{bdry-estimate2-quantitative} 
for the Dirichlet problem of supercritical and critical phase dHYM equations on a class of manifolds with pseudoconcave boundary, including the following products. Notice also that the double normal boundary estimate technique developed by Trudinger \cite{Trudinger95} is not applicable in the critical phase case, owing to the absence of concavity. Such a pseudoconcavity assumption on $\partial M$ enables us to overcome this difficulty and obtain the quantitative boundary estimate, which in particular yields the gradient estimate as a direct consequence.

Before stating our result, some notation is in order.
Let $(X,\omega_X)$ be a  closed  Hermitian manifold (compact without boundary)  of complex dimension $n-1$, 
and let $(\bar S,\omega_S)$ be a compact Riemann surface   of smooth boundary. Let $\pi_1: X\times \bar S\to X$ and $\pi_2: X\times \bar S\to \bar S$ be the canonical projections. Denote the product $M=X\times S$, and let $\omega$ be a Hermitian metric compatible with the standard  complex structure. 
Such a product case is of particular interest, as it closely connects  to geodesics in the space of almost calibrated $(1,1)$-forms on a closed K\"ahler manifold (cf. \cite{Collins-Yau2021,ChuCollinsLee2021}).

On such a product, we solve the Dirichlet problem for the critical dHYM equation under an asymptotic condition, rather than under a subsolution assumption.


	\begin{theorem}
		\label{thm2-existence-products}
		Let $(M,\omega)=(X\times S,\omega)$ be as above. 
		The Dirichlet problem \eqref{Dirichlet-problem2-critical} admits a unique  solution $u\in C^\infty(\bar M)$  with the boundary data  $\varphi\in C^\infty(  \partial M)$, provided  that there is  $\underline{u}\in C^2(\bar M)$ satisfying  
		\begin{equation}
			\label{subsolution2-cone-Dirichlet}
			\begin{aligned}
				\lim_{t\to +\infty}	\sum_{j=1}^n \arctan \lambda_j[\chi_{\underline{u}}+t\pi_2^*\omega_S]>(n-2)\frac{\pi}{2} 
				\textrm{ in  } X\times  S, \quad 
				\underline{u}=\varphi \textrm{ on } X\times \partial S. 
			\end{aligned}
		\end{equation}  
	\end{theorem}
	
	\begin{remark}
		As noted in  \cite{yuan-AnnPDE}, the  asymptotic condition \eqref{subsolution2-cone-Dirichlet} allows us to construct strict subsolutions. 
		Our construction starts with the solution $h$ to  
		\begin{equation}
			\begin{aligned}
				\Delta_S h=1 \textrm{ in } \bar S, \quad h=0 \textrm{ on } \partial S.  \nonumber 
			\end{aligned}
		\end{equation}
		Define $\underline{u}_t = \underline{u}+th.$
The  asymptotic condition  \eqref{subsolution2-cone-Dirichlet}
yields  
		\begin{equation} 
			\begin{aligned}
				\sum_{j=1}^n \arctan \lambda_j[\chi_{\underline{u}_t}]>(n-2)\frac{\pi}{2} 
				\textrm{ in  } X\times \bar S, \quad 
				\underline{u}=\varphi \textrm{ on } X\times \partial S, \nonumber
			\end{aligned}
		\end{equation}  
	provided $t\gg1$.
		Such a  function $\underline{u}_t$ is a strict subsolution to \eqref{Dirichlet-problem2-critical}.
	\end{remark}
	
	Let  
	$\chi'$  be a smooth real $(1,1)$-form on $\bar X$, and	$\chi''$   a smooth real $(1,1)$-form on $\bar S$.
	When $(M,\omega)= (X\times S,\pi_1^*\omega_X+\pi_2^*\omega_S)$ is the standard product, and $\chi=\pi_1^*\chi'+\pi_2^*\chi''$, with the aid of 
	\cite[Lemma 1.2]{CNS3} or the quantitative version 
	\cite[Lemma 3.12]{yuan-AnnPDE},  the asymptotic condition \eqref{subsolution2-cone-Dirichlet} can be reduced to \eqref{subsolution3-cone-Dirichlet} below.
	\begin{corollary}
		\label{coro-15}
		Let 
	 $(M,\omega)= (X\times S,\pi_1^*\omega_X+\pi_2^*\omega_S)$ 
	 and $\chi=\pi_1^*\chi'+\pi_2^*\chi''$
		be as above. Let $\lambda'[\chi']$ be an $n$-tuple of eigenvalues of $\chi'$ with respect to $\omega_X$.
Assume
	\begin{equation}
			\label{subsolution3-cone-Dirichlet}
			\begin{aligned}
				\sum_{j=1}^{n-1}	\arctan	\lambda_{j}' [\chi']>(n-3)\frac{\pi}{2}
				\quad \textrm{ in } X.
			\end{aligned}
		\end{equation} 
		Then there is a unique   function  $u\in C^\infty (\bar M)$  satisfying
		\begin{equation} 
			\label{dirichlet-115}
			\begin{aligned}
				\sum_{j=1}^n  \arctan \lambda_j[\chi_u] =(n-2)\frac{\pi}{2} \textrm{ in } X\times \bar S, \quad u=0 \textrm{ on } X\times \partial S. 
			\end{aligned}
		\end{equation} 
	\end{corollary}

\begin{remark} 
	
 Condition \eqref{subsolution3-cone-Dirichlet} depends only on the triple $(X,\omega_X,\chi')$, not on any information of $(S,\omega_S, \chi'')$. Thus the solvability of the Dirichlet problem \eqref{dirichlet-115} on the product manifold $X \times S$ is fully determined by the factor $X$. When $X$ is K\"{a}hler, one may appeal to the work of Pingali \cite{Pingali2022SLPhase} (for complex dimension $3$) and Lin \cite{LinCM-2023Adv,LinCM-arXiv23} (for dimensions $3$, $4$, and general dimensions) to construct a $\chi'$ satisfying \eqref{subsolution3-cone-Dirichlet} by solving the deformed Hermitian-Yang-Mills equation on $X$. (See also \cite{Chu-Lee-Takahashi2024} for more work on a Nakai-Moishezon type criterion over certain algebraic manifolds.) Therefore, Corollary \ref{coro-15} reduces the higher-dimensional problem to a lower-dimensional one on $X$.

	\end{remark}

		We shall point out that, even in the product case, the proofs of  \eqref{estimate-quantitative} and 
		 \eqref{bdry-estimate2-quantitative} are much  complicated than that of  \cite{Chen} for complex Monge-Amp\`ere equation,  
		due to the lack of the concavity of
		  critical phase dHYM operator.   
		The convexity of level sets is used in place of the concavity of the operator, a strategy that has also played a crucial role in the regularity theory of the special Lagrangian equation \eqref{real-SL1}: for $|\Theta| < (n-2)\frac{\pi}{2}$, $C^{1,\alpha}$-singular solutions exist (Nadirashvili-Vl\u{a}du\c{t} \cite{Nadirashvili2013Vluaduct}; Wang-Yuan \cite{Wang2013Yuan}), and Lipschitz singular solutions were also constructed by Mooney-Savin \cite{Mooney2024Savin}. 
		With these estimates in hand, the blow-up argument of Fu-Yau-Zhang \cite{Fu-Yau-Zhang2-2026} can be adapted to the boundary setting, yielding the full gradient estimate and the existence of admissible solutions to the Dirichlet problem for the critical phase dHYM equation.
		
		We remark that new problematic terms of the form $|\sum f_i\lambda_i|$ arise in the proof of the first and second order estimates up to the boundary, due to the absence of concavity. These are technical obstacles, in contrast to the usual case of concave equations. As usual, one may use $\underline{u}-u$ in the construction of the auxiliary function to overcome the difficulties caused by geometric quantities and the equation. However, since the operator is not concave, the term $\mathcal{L}(\underline{u}-u)$ may be negative somewhere. Furthermore, in the proof of the quantitative boundary estimate \eqref{bdry-estimate2-quantitative}, there are some bad terms involving $\sum f_i|\lambda_i|$. Observe that
		\begin{equation}
			\label{inequality2-bdy-esti}
			\sum f_i |\lambda_i|
			=\sum_{i=1}^n f_i\lambda_i-2\sum_{\lambda_i<0} f_i\lambda_i	=  2\sum_{\lambda_i\geq 0} f_i\lambda_i-\sum_{i=1}^n f_i\lambda_i.   
		\end{equation}
		When $f$ is a concave function in $\Gamma$, as in \cite{Guan-Dirichlet}, the trouble terms involving $\sum f_i\lambda_i$ in both cases can be treated by inequalities arising from the concavity assumption. 
		Nevertheless, this trick has a limitation in the critical phase case, due to the absence of concavity of the critical phase dHYM operator. To manage the problematic terms involving $|\sum f_i\lambda_i|$, we prove a lemma for $\mathcal{C}$-subsolutions in Section \ref{sec-3}.

 For simplicity, denote $\mathfrak{g}=\chi_u$, $\mathfrak{\underline{g}}=\chi_{\underline{u}}$, and $\mathcal{L}$ the linearized operator of  \eqref{main-equ2-Hessian}
 \begin{equation} 
 	\begin{aligned}
 		\mathcal{L} v = F^{i\overline{j}} v_{i\overline{j}},
 	\end{aligned}
 \end{equation}  
 where $F^{i\bar j}=\frac{\partial F(\mathfrak{g})}{\partial \mathfrak{g}_{i\bar j}}$.  Throughout this paper, all covariant derivatives are taken with respect to the Chern connection $\nabla$ of $\omega$. 	
 
	The paper is organized as follows. 
	In Section \ref{sec-2} we prove the existence of the Dirichlet problem, while the derivation of {\em a prior} estimates
	 up to second order derivatives 
	 are leave to Sections \ref{sec-4} and \ref{sec-5}.
	In Section \ref{sec-3} we prove some properties of $\mathcal{C}$-subsolution.

	\section{Existences of the Dirichlet problem}
		\label{sec-2}

	
	\subsection{Dirichlet problem (I): supercritical phase case}

	By the maximum principle and the existence of subsolution, 
	we have 
	\begin{equation}\label{key-14-yuan3}
		\begin{aligned}
			\sup_{M}|u|+	\sup_{\partial M} |\nabla u|  \leq C_1, 
		\end{aligned}
	\end{equation}
	where $C_1$ is a uniform constant depending on $|\underline{u}|_{C^1(\bar M)}$ and other known data. 
	
	
	\begin{lemma}
		[{\cite[Lemma 2.2]{Collins-Picard-Wu2017}}]
		\label{lemma1-Collins-Picard-Wu}
		Fix $\theta_0>(n-2)\frac{\pi}{2}$. 
		There is a sufficiently large constant $A$ depending on $\theta_0$ such that 
		$\tilde{f}(\lambda)=-e^{-A\sum_{i=1}^n \arctan\lambda_i}$ 
		is concave in $\big\{\lambda\in\mathbb{R}^n: \sum_{i=1}^n \arctan\lambda_i\geq \theta_0\big\}.$
	\end{lemma} 
When $\psi$ satisfies \eqref{supercriticalphase-2},  
the equation \eqref{Dirichlet-problem1} can be rewritten as a concave equation.
	Following closely the proof of boundary estimate  presented in \cite{yuan2021cvpde}, we can make  use of Lemmas
	\ref{lemma1-Collins-Picard-Wu}  and      \ref{lemma2-subsolution} 
	  to derive the boundary estimate
	\begin{equation}
		\begin{aligned}
			\sup_{\partial M} |\nabla^2 u| \leq C_2,  \nonumber
		\end{aligned}
	\end{equation}
	where $C_2$ is a constant   depending on $|u|_{C^1(\bar M)}$ and other known data.  
Moreover,  
	using the concavity of $\tilde{f}$, 
together with the techniques in \cite{HouMaWu2010,Gabor},
	we can  
	prove 
	\begin{align*}
		\sup_{M} |\partial\overline{\partial}u| \leq C_3\Big(1+\sup_{  M}|\nabla u|^2+\sup_{\partial M} |\partial\overline{\partial}u|\Big).
	\end{align*}
In addition, 
	Corollary \ref{thm1-dHYM-gradient} gives the gradient estimate. 
	Therefore,  for the supercritical phase dHYM equation, 
	we obtain the complex Hessian estimate \eqref{Hessian-estimate1}. 
The equation is then uniformly elliptic, allowing us to  derive a real Hessian bound $\sup_M|\nabla^2 u|\leq C.$
	The Evans-Krylov theorem then gives  the desired $C^{2,\alpha}$-estimate. 
	Finally, using a continuity method   we can complete the proof of  Theorem \ref{thm1-existence-supercritical}.

		%
		%
		%
		%
		%
		%
		%
		%

	\subsection{The Dirichlet problem (II): critical phase case}
	\label{sec4}
	
	 We prove the following existence for the Dirichlet problem of the critical dHYM equation. 
To this end, we assume that the boundary is  \textit{pseudoconcave} as defined below.
	 \begin{definition}
	 	\label{def1-pseudoconcave}
	 	$\partial M$ is  \textit{pseudoconcave} if the Levi form $L_{\partial M}$  
	 	is negative semi-definite. 
	 	
	 \end{definition}

	\begin{theorem}
		\label{thm3-existence-critical}
		
		Let $(\bar M^n, \omega)$ be a compact Hermitian manifold with smooth psedoconcave boundary.
		Suppose that the Dirichlet problem \eqref{Dirichlet-problem2-critical} with boundary data $\varphi\in C^\infty(\bar M)$ admits a strict subsolution $\underline{u}\in C^2(\bar M)$. Then the Dirichlet problem possesses a unique   solution $u\in C^\infty(\bar M)$. 
		
	\end{theorem}
	

	
		\begin{proof}
			The uniqueness is standard. 
Below, we prove the existence. 	  
	For $t>0$,	consider 
				\begin{equation}		
			\label{Dirichlet-problem-pert2}
			\begin{aligned}
				\sum_{j=1}^n	\arctan\lambda_j[\chi_{u^t}]
				=t+(n-2)\frac{\pi}{2}
			\textrm{ in } \bar M, \quad 
				u^t= \varphi 
			 \textrm{ on } \partial M.  
			\end{aligned}
		\end{equation}
Since   $\underline{u}$ is a strict subsolution to the Dirichlet problem  \eqref{Dirichlet-problem2-critical}, it is also a subsolution to the supercritical Dirichlet problem \eqref{Dirichlet-problem-pert2}  when $0<t\ll1$. 
Hence, such \eqref{Dirichlet-problem-pert2} admits a smooth solution $u^t$ according to Theorem \ref{thm1-existence-supercritical}.  
				By Theorem \ref{thm2-second-order}, we have 
		\begin{equation}
			\sup_{ M} |\partial\overline{\partial}u^t| \leq C_3\Big(1+\sup_{ M}|\nabla u^t|^2+\sup_{\partial M} |\partial\overline{\partial}u^t|\Big), \quad 
			\textrm{independently of } t. \nonumber
		\end{equation}
		Coupled with Corollary \ref{coro-45} and Fu-Yau-Zhang's \cite{Fu-Yau-Zhang2-2026} blow-up analysis, we can derive gradient estimate for  \eqref{Dirichlet-problem-pert2}, and hence
		\begin{equation}
			\begin{aligned}
				\sup_M|\partial\overline{\partial} u^t|\leq C, \quad 
				\textrm{independently of } t. \nonumber  
			\end{aligned}
		\end{equation}
		Furthermore, 	according to some of results in    \cite{Lian2020Zhang} and \cite{Caffarelli2000Yuan}, respectively,  we can obtain   boundary  and  interior $C^{2,\alpha}$-estimates for the solution to the
		 Dirichlet problem \eqref{Dirichlet-problem-pert2}. 
		Let $t\to0^+$, we obtain a solution $u\in C^{\infty} (\bar M)$ of  \eqref{Dirichlet-problem2-critical}.
	
		\end{proof}


		\section{Properties of   $\mathcal{C}$-subsolution}
	\label{sec-3}
	
	We prove a   lemma for $\mathcal{C}$-subsolution.  
Some notion and notations are in order.
For  	\eqref{main-equ2-Hessian},
we call $u\in C^2(\bar M)$ an admissible function if $\lambda[\chi_u]\in \Gamma$ in $\bar M$. 
	Denote
	\begin{equation}
		\begin{aligned}
			\Gamma^\sigma=\{\lambda\in\Gamma: f(\lambda)>\sigma\},  \nonumber
		\end{aligned}
	\end{equation}
	and let $\partial\Gamma^\sigma$ be the boundary of $\Gamma^\sigma$.
	Denote $\bar\Gamma^\sigma=\Gamma^\sigma\cup\partial\Gamma^\sigma$. 
	Throughout this paper, we further assume  that such $\sigma$ is a parameter with
	\begin{equation}
		\label{elliptic-2}
		\begin{aligned}
			f_i(\lambda) >0 \textrm{ in } \partial\Gamma^\sigma.
		\end{aligned}
	\end{equation}
	This can  be viewed as a  nondeneracy condition.
	For such $\sigma$, we have 
	\begin{equation} 
		\begin{aligned}
			\partial\Gamma^\sigma=\big\{\lambda\in\Gamma: f(\lambda)=\sigma\big\} \textrm{ and } \bar\Gamma^\sigma=\{\lambda\in\Gamma: f(\lambda)\geq \sigma\}.
			\nonumber
		\end{aligned}
	\end{equation}
	Let $f$ be as above, and assume further that $\partial\Gamma^\sigma$ is convex  in the sense that 
	\begin{equation}
		\label{convex-levelset1}
		\begin{aligned}
			f(t\lambda+(1-t)\mu)\geq \sigma, \quad  \forall \lambda, \, \mu\in\partial\Gamma^\sigma, \, \forall t\in [0,1]. 
		\end{aligned}
	\end{equation}

	Below we introduce a notion of $\mathcal{C}$-subsolution. 
	
	\begin{definition}
		[$\mathcal{C}$-subsolution]
		\label{def1-C-subsolution}
		We call  $\underline{u}\in C^2(\bar M)$ is a $\mathcal{C}$-subsolution to \eqref{main-equ2-Hessian},  if  for any $z\in M$  the following set is bounded
		\[ \Big\{ \mu\in\Gamma: f(\mu)=\psi(z),  \, \mu  \in \lambda [\chi_{\underline{u}}](z)+\Gamma_n \Big\}.\] 
	\end{definition}

	The $\mathcal{C}$-subsolution was developed  by Guan \cite{Guan12a} and Sz\'ekelyhidi \cite{Gabor}. See also \cite{Guan2024-ANS}. 
	For the $J$-equation and  inverse $\sigma_k$-equations, the $\mathcal{C}$-subsolution assumption reduces to the cone condition   in \cite{SW08} and \cite{FLM2011}, respectively.
For the dHYM equation   
	\begin{equation}
		\label{dHYM-equ2}
		\begin{aligned}
			\sum_{j=1}^n	\arctan
			\lambda_j[\chi_u]
			=\psi,
		\end{aligned}
	\end{equation}
one can check that 
$\underline{u}$ is a $\mathcal{C}$-subsolution, if
\begin{equation}
\label{C-subsolution2-dHYM}
\begin{aligned}
	\sum_{j\neq i} \arctan \lambda_j[\chi_ {\underline{u}}]>\psi-\frac{\pi}{2}
	\quad \textrm{ in } \bar M, \,\, \forall 1\leq i\leq n.
\end{aligned}
\end{equation}
In particular, for \eqref{dHYM-equ3} the condition \eqref{C-subsolution2-dHYM} reduces to 
\begin{equation}
	\label{C-subsolution-dHYM}
	\sum_{j\neq i} 
	\arctan \lambda_j[\chi_{\underline{u}}]>\theta-\frac{\pi}{2} \quad \textrm{ in } \bar M, \,\,  \forall 1\leq i\leq n. 
\end{equation}

 We prove a lemma for $\mathcal{C}$-subsolution. 
 This type of lemma  can be dated back to the work of Guan \cite{Guan12a,Guan-Dirichlet}.  See also \cite{Gabor,yuan-AnnPDE} for some extensions.

	 \begin{lemma}
	 	\label{lemma2-subsolution}
	 	Suppose  there is a constant $\sigma_0$ so that  
	 	\eqref{elliptic-2} and   \eqref{convex-levelset1} hold 
	 	for  
	 	all $\sigma\in [\sigma_0, \sup_\Gamma f)$.  
	 	 Assume  the right-hand side of \eqref{main-equ2-Hessian}
	 	 is a smooth function  with  
	 	\begin{equation}
	 		\label{assump2-psi}
	 		\begin{aligned}
	 			\sigma_0\leq \psi< \sup_\Gamma f
	 			\quad \textrm{ in } \bar M.  
	 		\end{aligned}
	 	\end{equation}
	 	Let $\underline{u}\in C^2(\bar M)$   be a $\mathcal{C}$-subsolution  to 	\eqref{main-equ2-Hessian}. Then 
	 	there is a uniform positive constant $\varepsilon$ such that for any admissible solution $u\in C^2(\bar M)$, we have  either
	 	\begin{equation}
	 		\label{inequ1-subsolution0}
	 		\begin{aligned}   
	 			\mathcal{L}(\underline{u}-u)
	 			\geq  \varepsilon \, \Big(F^{p\bar q}g_{p\bar q}+\big|F^{p\bar q}\mathfrak{g}_{p\bar q}\big|\Big),  
	 		\end{aligned}
	 	\end{equation}
	 	or 
	 	\begin{equation}	
	 		\label{inequ2-subsolution0}
	 		\begin{aligned}
	 			F^{i\bar j} \geq  \varepsilon \, \Big( F^{p\bar q}g_{p\bar q}+\big|F^{p\bar q}\mathfrak{g}_{p\bar q}\big|\Big) \cdot  g^{i\bar j}.   
	 		\end{aligned}
	 	\end{equation}
	 	
	 \end{lemma} 
 
 \begin{proof}
 	
The conclusion follows from \cite[Lemma 6.2]{CNS3} and Lemma \ref{lemma1-subsolution} below.
 \end{proof}

	\begin{remark}
	If in addition $f$ is a concave function in $\Gamma$, then, by \cite[Lemma 3.3]{yuan-AnnPDE}, 
	the term  $\varepsilon \, \big(F^{p\bar q}g_{p\bar q}+ |F^{p\bar q}\mathfrak{g}_{p\bar q} |\big)$ in both
 \eqref{inequ1-subsolution0} and \eqref{inequ2-subsolution0} can be strengthened to
	$ \varepsilon' \big(1+ F^{p\bar q}g_{p\bar q}+ |F^{p\bar q}\mathfrak{g}_{p\bar q} |\big)$.

\end{remark}

	\begin{lemma}
		\label{lemma1-subsolution}
		Suppose there is a constant $\sigma_0$ such that both
		\eqref{elliptic-2} and \eqref{convex-levelset1} hold for
		some $\sigma\in [\sigma_0, \sup_\Gamma f).$  Fix such $\sigma\in [\sigma_0, \sup_\Gamma f)$. Suppose $\mu\in\mathbb{R}^{n}$ 
		satisfies for some  $\delta$, $R>0$ that
		\begin{equation}
			\label{set2-bound-2}
			\begin{aligned} 
				(\mu-2\delta \vec{\bf 1}+\Gamma_n) \cap \partial\Gamma^\sigma \subset B_R(0). 
			\end{aligned}
		\end{equation}
There is a constant $\varepsilon$ depending   on  $\sigma$, $\mu$, $\delta$, $R$, $f$  
		such that if $\lambda\in\partial\Gamma^\sigma$, then either
		\begin{equation}
			\label{inequ-case1-2}
			\begin{aligned}
				\sum_{i=1}^n f_i(\lambda) (\mu_i-\lambda_i) \geq  \varepsilon \Big(\sum_{j=1}^n f_j(\lambda)+\big|\sum_{j=1}^n f_j(\lambda)\lambda_j\big|\Big),
			\end{aligned}
		\end{equation}
		or 
		\begin{equation}
			\label{inequ-case2-2}
			\begin{aligned}
				f_i(\lambda) \geq  \varepsilon \Big(\sum_{j=1}^n f_j(\lambda) +\big|\sum_{j=1}^n f_j(\lambda)\lambda_j\big| \Big), \quad \forall 1\leq i\leq n.
			\end{aligned}
		\end{equation}
		
	\end{lemma}


	\begin{proof}
		
	The proof is a modification of that of \cite[Lemma 3.1]{yuan-AnnPDE}. 
By \eqref{convex-levelset1} and \eqref{elliptic-2},  we obtain
		\begin{equation}
			\label{concave-weak2-level}
			\begin{aligned}
				\sum_{i=1}^n	f_i(\lambda) (\mu_i-\lambda_i) \geq 0,
				\quad  \forall \lambda\in\partial\Gamma^\sigma, \,\, \forall\mu\in\bar\Gamma^\sigma
			\end{aligned}
		\end{equation}

		Denote $\tilde{\mu}=\mu-\delta \vec{\bf 1}$. By \eqref{set2-bound-2},
		there is a  positive constant $R_0$ depending only on $\tilde{\mu}$ and $R$ such that 
		\begin{equation}
			\label{key1-proof-lemma3.2}
			\begin{aligned}  
				f(\tilde{\mu}+R_0\vec{\bf e}_i)>\sigma, \,\,\, \tilde{\mu}+R_0\vec{\bf e}_i\in\Gamma, \quad \forall 1\leq  i\leq  n, 
			\end{aligned}
		\end{equation} 
		where $\vec{\bf e}_i$ 
		is the $i$-th standard basis vector in $\mathbb{R}^n$.  
		From \eqref{key1-proof-lemma3.2} we can see that
		there is a small constant $0<\epsilon_1\ll1$  depending only on $\tilde{\mu}$ and $\delta$ such that 
		\begin{equation} 
			\label{key1-proof-lemma3.2-2}
			f((1+\epsilon_1)\tilde{\mu}+R_0\vec{\bf e}_i)>\sigma, \, \,	f((1-\epsilon_1)\tilde{\mu}+R_0\vec{\bf e}_i)>\sigma, \quad \forall 1\leq i\leq n.
		\end{equation}  
		Fix such $\epsilon_1$,  we take  
		\begin{equation}
			\label{def-c}
			\begin{aligned}
				\frac{1}{1+c}=
				\begin{cases}
					1-\epsilon_1 \,& \mbox{ if } \sum_{i=1}^n f_i(\lambda)\lambda_i\geq0,\\
					1+\epsilon_1 \,& \mbox{ otherwise.}
				\end{cases}
			\end{aligned}
		\end{equation}
		
		Below we prove that the conclusion holds for 
		$\varepsilon= \min
		\Big\{   \frac{\delta(1-\epsilon_1)}{2R_0}, \frac{\epsilon_1}{2R_0}, 
		\frac{\delta}{2},\frac{\epsilon_1}{2(1+\epsilon_1)}\Big\}.$
		Without loss of generality,  
		we assume $f_1(\lambda)\geq  \cdots \geq  f_n(\lambda).$
		  
		If 
		$f_n(\lambda)> \frac{\delta}{2R_0(1+c)}\sum_{i=1}^n f_i(\lambda)
		+\frac{c}{2R_0(1+c)}\sum_{i=1}^n f_i(\lambda)\lambda_i, $ 
		then by \eqref{def-c} we obtain
		$$f_n(\lambda)> \frac{\delta(1-\epsilon_1)}{2R_0 }\sum_{i=1}^n f_i(\lambda)
		+\frac{\epsilon_1}{2R_0}
		\big|\sum_{i=1}^n f_i(\lambda)\lambda_i\big|.$$ 
		
		From now on we assume  
		$$  \frac{\delta}{2(1+c)}\sum_{i=1}^n f_i(\lambda)		+\frac{c}{2(1+c)}\sum_{i=1}^n f_i(\lambda)\lambda_i	\geq  R_0f_n(\lambda). $$
		Note $\mu=\tilde{\mu}+\delta \vec{\bf 1}.$
		By the concavity of $f$, using \eqref{concave-weak2-level} and \eqref{key1-proof-lemma3.2-2} we have
		\begin{equation} 
			\begin{aligned}
				\frac{1}{1+c}	\sum_{i=1}^n f_i(\lambda) (\mu_i-\lambda_i)    
				=\,&   
				\sum_{i=1}^{n-1} f_i(\lambda) \Big(\frac{1}{1+c}\tilde{\mu}_i-\lambda_i \Big)   	+ f_n (\lambda) \Big(\frac{1}{1+c}\tilde{\mu}_n
				+R_0-\lambda_n\Big) 	 
				\\\,&  
				+\frac{\delta}{1+c}\sum_{i=1}^n f_i(\lambda)	 +\frac{c}{1+c}\sum_{i=1}^n f_i(\lambda)\lambda_i
				-R_0f_n(\lambda)
				\\ 
				\geq \,& 
				\frac{\delta}{1+c}\sum_{i=1}^n f_i(\lambda)	 
				+\frac{c}{1+c}\sum_{i=1}^n f_i(\lambda)\lambda_i
				-R_0f_n(\lambda)
	\\\geq  \,&
\frac{\delta}{2(1+c)}\sum_{i=1}^n f_i(\lambda)+\frac{\epsilon_1}{2 }
\big|\sum_{i=1}^n f_i(\lambda)\lambda_i \big|. \nonumber
			\end{aligned}
		\end{equation}  
		That is
		\begin{align*}
			\sum_{i=1}^n f_i(\lambda) (\mu_i-\lambda_i)  
			\geq  
			\frac{\delta}{2}
			\sum_{i=1}^n f_i(\lambda)
			+\frac{ \epsilon_1}{2(1+\epsilon_1)}\big|\sum_{i=1}^n f_i(\lambda)\lambda_i\big|.
		\end{align*}

	\end{proof}

 \medskip 
		\section{Some estimates 
		without concavity assumption}
		\label{sec-4}


\subsection{Hypercritical phase case}
We directly derive   gradient estimate 
	under the extra assumptions	 
	\begin{equation}
		\label{key-assumption2}
		\begin{aligned}
			\sum_{i=1}^n f_i(\lambda)\lambda_i^2 \leq 
			C_0\Big(1+\sum_{i=1}^n f_i(\lambda)+ \big|\sum_{i=1}^n f_i(\lambda) \lambda_i \big|\Big) \quad \textrm{ in } \partial\Gamma^\sigma 
		\end{aligned}
	\end{equation} 
for some $C_0>0$, and 	
\begin{equation}
	\label{key-assumption3}
	\begin{aligned}
		\sum_{i=1}^n f_i(\lambda)  +\big|\sum_{i=1}^n f_i\lambda_i
		\big| \geq \kappa(\sigma) >0
		\quad \textrm{ in } \partial\Gamma^\sigma.
	\end{aligned}
\end{equation}
	
	\begin{theorem}
		\label{thm1-gradient1}
		Suppose that there is a constant $\sigma_0$ such that  
		\eqref{elliptic-2},   \eqref{convex-levelset1} and  \eqref{assump2-psi} hold simultaneously for 
		all $\sigma\in [\sigma_0, \sup_\Gamma f)$. 
		Assume both    \eqref{key-assumption2} and  \eqref{key-assumption3}  hold for
		all $\sigma\in [\inf_M\psi, \sup_M \psi]$.  
		Suppose in addition that 
		\eqref{main-equ2-Hessian} admits a $\mathcal{C}$-subsolution $\underline{u}\in C^2(\bar M)$.  Then any admissible solution $u\in C^3(M)\cap C^1(\bar M)$ to 	\eqref{main-equ2-Hessian} shares   a uniform gradient bound
		\begin{equation}
			\begin{aligned}
				\sup_M |\nabla u| \leq 
				C\Big(1+\sup_{\partial M}|\nabla u|\Big).  \nonumber
			\end{aligned}
		\end{equation}
	\end{theorem}
	
	\begin{proof}

Given the $\mathcal{C}$-subsolution $\underline{u}$, 
using  Lemma \ref{lemma2-subsolution}, together with 
the   assumption \eqref{key-assumption3},
  there is a uniform positive constant $\varepsilon_0$ such that, either
	\begin{equation}
		\label{inequ1-subsolution}
		\begin{aligned}   
			\mathcal{L}(\underline{u}-u)
			\geq  \varepsilon_0 \, \Big(1 + F^{p\bar q}g_{p\bar q}+\big|F^{p\bar q}\mathfrak{g}_{p\bar q}\big|\Big),
		\end{aligned}
	\end{equation}
	or 
	\begin{equation}	
		\label{inequ2-subsolution}
		\begin{aligned}
			F^{i\bar j} \geq  \varepsilon_0 \, \Big(1 + F^{p\bar q}g_{p\bar q}+\big|F^{p\bar q}\mathfrak{g}_{p\bar q}\big|\Big) \cdot g^{i\bar j}. 
		\end{aligned}
	\end{equation}

Consider $\phi = A e^{\eta}$, where $\eta = B[\underline{u} - u - \inf_M (\underline{u} - u)]$, and $A$, $B$ are positive constants to be determined later. 
	Suppose that $e^{\phi} |\nabla u|^2$ achieves the maximum at an interior $p \in M$.
	We choose local complex coordinates $z = (z^1, \dots, z^n)$ around $p$, such that at the origin $p$, $g_{i\bar{j}} = \delta_{ij}$, $\mathfrak{g}_{i\bar{j}} = \lambda_i \delta_{ij}$, $F^{i\bar{j}} = f_i \delta_{ij}$.
	Then at $p$,
	\begin{equation}
		\label{gradient-45}
		\begin{aligned}
			\frac{(|\nabla u|^2)_i}{|\nabla u|^2} + \phi_i = 0, \quad
			\frac{(|\nabla u|^2)_{i\bar{i}}}{|\nabla u|^2} - \frac{|(|\nabla u|^2)_i|^2}{|\nabla u|^4} + \phi_{i\bar{i}} \le 0.
		\end{aligned}
	\end{equation}

	In what follows the computations are done at $p$. 
	We have the standard formulas
		\begin{equation}
		\label{deco1}
		\begin{aligned}
			u_{i\bar j k}-u_{k\bar j i}  = \,& T^l_{ik}u_{l\bar j},  \\ 
			u_{1\bar 1 i\bar i}-u_{i\bar i 1\bar 1} =R_{i\bar i 1\bar p}u_{p\bar 1}-
			R_{1\bar 1 i\bar p}u_{p\bar i} \,& +2\mathfrak{Re}\{\bar T^{j}_{1i}u_{i\bar j 1}\}+T^{p}_{i1}\bar T^{q}_{i1}u_{p\bar q},  
		\end{aligned}
	\end{equation}
	where  
	$ 
	R_{i\bar j k\bar l}=-\partial_{\bar j}\partial_i g_{k\bar l}
	+g^{p\bar q}\partial_i g_{k\bar q}\partial_{\bar j}g_{p\bar l} 
	$ and $T^k_{ij}=g^{k\bar l} (\partial_i g_{j\bar l}-\partial_j g_{i\bar l})$.
	
	 By straightforward computation
\begin{equation}
	\label{gradient-46}
	\begin{aligned}
(|\nabla u|^2)_i = \sum_k \big(u_{ki} u_{\overline{k}} + u_k u_{i\overline{k}}\big), 
	\end{aligned}
\end{equation}
\begin{equation}
	\label{gradient-47} 
	\begin{aligned}
		(|\nabla u|^2)_{i\overline{i}}  = \,&   
		\sum_k |u_{ki}|^2 + 2\sum_k \mathfrak{Re} \big(u_{i\overline{i}k} u_{\overline{k}} \big)
		+ \sum_{k,l} R_{i\overline{i}k\overline{l}} u_l u_{\overline{k}}
		\\
	\,& 
	+ \sum_k \big|u_{i\bar k}-\sum_l T_{il}^k u_{\overline{l}}\big|^2
		- \sum_k \big|\sum_l T_{il}^k u_{\overline{l}}\big|^2. 
	\end{aligned}
\end{equation}
Using the Cauchy-Schwarz inequality and  \eqref{gradient-45} yields
	\begin{equation}
		\label{gradient-49-proof}
		\begin{aligned}
				|(|\nabla u|^2)_i|^2 \leq |\nabla u|^2 \sum_k |u_{ki}|^2
			- 2|\nabla u|^2 \sum_k \mathfrak{Re} \big(u_k u_{i\overline{k}} \phi_{\overline{i}} \big). 
		\end{aligned}
	\end{equation}
	
	Differentiating the equation \eqref{main-equ2-Hessian}, one gets
	\[
	F^{i\overline{i}}  u_{i\overline{i}k}  
	=  \psi_k - F^{i\overline{i}} \chi_{i\overline{i},k}.
	\] 
	Thus 
	\[
	\mathcal{L}(|\nabla u|^2) \geq F^{i\overline{i}} |u_{ki}|^2 
	+2\mathfrak{Re}
	\big[(\psi_k - F^{i\overline{i}} \chi_{i\overline{i},k})u_{\bar k}\big]
	- C|\nabla u|^2 \sum F^{i\overline{i}}.
	\] 
	
	Next,  
	\begin{equation}
		\begin{aligned}
			\phi_i = \phi \eta_i, \quad 
			\phi_{i\overline{i}} = \phi \big(|\eta_i|^2 + \eta_{i\overline{i}}\big), \quad 
			\mathcal{L}\phi = \phi\mathcal{L}\eta + \phi F^{i\overline{i}}|\eta_i|^2. \nonumber
		\end{aligned}
	\end{equation}
	Using the Cauchy-Schwarz inequality, one obtains
	\[
	2\phi^{-1} \mathfrak{Re}  \big(u_k u_{i\overline{k}} \phi_{\overline{i}}  \big)
	\geq 2 \mathfrak{Re} 
	 \big(\mathfrak{g}_{i\overline{k}} u_k \eta_{\overline{i}}  \big)
	- \frac{1}{2}|\nabla u|^2 |\eta_i|^2 - C|\nabla u|^2.
	\] 
	In conclusion, by \eqref{gradient-45} we have
	\begin{equation}
		\label{inequ2-final-1}
		\begin{aligned} 
			\frac{1}{2}F^{i\overline{i}}|\eta_i|^2 + \mathcal{L}\eta 
		 - \frac{C}{\phi |\nabla u|} \Big(1 + \sum F^{i\overline{i}} \Big)
			- \Big(C+ \frac{C }{\phi} \Big) \sum F^{i\overline{i}}
			\leq -  \frac{2}{|\nabla u|^2} \mathfrak{Re}   \Big(F^{i\overline{i}} \mathfrak{g}_{i\overline{i}}
			u_i \eta_{\overline{i}}\Big).
		\end{aligned}
	\end{equation}

	Next we need to control the term of the right-hand side of \eqref{inequ2-final-1}. We follow \cite[Section 3]{yuan2018CJM}. Applying the Cauchy-Schwarz inequality, we obtain 
	\begin{equation}
		\begin{aligned}
			-2  \mathfrak{Re} 
			\big(F^{i\overline{i}} \mathfrak{g}_{i\overline{i}} u_i \eta_{\overline{i}} \big)
			\leq \frac{1}{4}|\nabla u|^2 F^{i\overline{i}}|\eta_i|^2 + 4  F^{i\overline{i}} \mathfrak{g}_{i\overline{i}}^2. \nonumber
		\end{aligned}
	\end{equation}
	Thus, together with \eqref{key-assumption2}, we get
	\begin{gather}
		\label{inequ2-final-2}
		\begin{aligned} 
			\frac{1}{4}F^{i\overline{i}}|\eta_i|^2 + \mathcal{L}\eta 
			- \frac{C}{\phi |\nabla u|} \Big(1 + \sum F^{i\overline{i}} \Big) 
			- C \Big(1+\frac{1}{\phi}\Big) \sum F^{i\overline{i}}   
			\\ 
			\leq \frac{C'}{|\nabla u|^2} \Big(1 + \sum F^{i\overline{i}} + \big| \sum F^{i\overline{i}}\mathfrak{g}_{i\bar i}\big|\Big).
		\end{aligned}
	\end{gather}

In the first case \eqref{inequ1-subsolution}, we obtain the gradient bound via  \eqref{inequ2-final-2}. In the second case \eqref{inequ2-subsolution}, we get 
\begin{align*}
\frac{1}{4}F^{i\overline{i}}|\eta_i|^2 + \mathcal{L}\eta
\geq 
\frac{\varepsilon_0 B^2 }{4}  |\nabla(u-\underline{u})|^2
\Big(1+\sum f_i +|\sum f_i\lambda_i| \Big)
+ B F^{i\bar i} \mathfrak{\underline{g}}_{i\bar i}-B\sum f_i\lambda_i.
\end{align*}
Together with  \eqref{inequ2-final-2}, we infer that $|\nabla u|\leq C.$

		\end{proof}
	
	\begin{remark}
		 
		 One can check that  both    \eqref{key-assumption2} and  \eqref{key-assumption3}  hold for $J$-equation, inverse $\sigma_k$ equation  and the hypercritical phase dHYM equation, which respectively yield the gradient estimates in  \cite{Guan2013Li,Guan2015Sun,yuan2018CJM}. 
	\end{remark}

For the dHYM equation \eqref{dHYM-equ2}, 
	the   conditions 	\eqref{elliptic-2},  \eqref{convex-levelset1}, \eqref{key-assumption2} and  \eqref{key-assumption3} all hold  for
	any $\sigma\in [\inf_M\psi, \sup_M \psi]$ 
	in the supercritical phase case.  
		As a special case of Theorem \ref{thm1-gradient1}, we obtain   gradient estimate for  supercritical phase dHYM equation.
	\begin{corollary}
		\label{thm1-dHYM-gradient} 
		Let $\psi\in C^\infty(\bar M)$ be a smooth function satisfying \eqref{supercriticalphase-2}. 
		Suppose that there is a function $\underline{u}\in C^2(\bar M)$ obeying \eqref{C-subsolution2-dHYM}.
		Then for any function $u\in C^3(M)\cap C^1(\bar M)$ subject to \eqref{dHYM-equ2}, 
		there is a uniform constant $C$ such that
		\begin{equation} 
			\begin{aligned}
				\sup_M|\nabla u| \leq C(1+\sup_{\partial M} |\nabla u|). \nonumber 
			\end{aligned}
		\end{equation}
		
	\end{corollary}
	
	\begin{proof}
		We can check that any function $\underline{u}\in C^2(\bar M)$ obeying \eqref{C-subsolution2-dHYM} is a $\mathcal{C}$-subsolution to \eqref{dHYM-equ2}.
		Let $f(\lambda) =\sum_{j=1}^n \arctan \lambda_j$, and 
		$\sigma_0=\inf_M\psi$.  
		By \eqref{supercriticalphase-2}, 
		\[ (n-2)\frac{\pi}{2}<\theta_0<n\frac{\pi}{2}.\]
		
		According to Theorem \ref{thm1-gradient1}, it suffices to verify that  \eqref{convex-levelset1}, \eqref{key-assumption2} and  \eqref{key-assumption3} simultaneously hold   for all $\sigma\in [\theta_0,n\frac{\pi}{2})$.  
		Firstly,  it is easy to see 
		\begin{equation}
			\begin{aligned}
				\sum_{i=1}^n f_i(\lambda)\lambda_i^2 =
				\sum_{i=1}^n \frac{\lambda_i^2}{1+\lambda_i^2}<n.\nonumber
			\end{aligned}
		\end{equation}
		Secondly, $\partial\Gamma^\sigma$ is convex for each $ \sigma\in [(n-2)\frac{\pi}{2}, n\frac{\pi}{2})$  according to \cite[Lemma 2.1]{YuanY2006PAMS}.  
		Finally, for any  $ \sigma\in [\theta_0, n\frac{\pi}{2})$, there is 
		 $\kappa=\kappa(\theta_0)>0$ depending only on $\theta_0$ such that   
		\begin{equation}
			\begin{aligned}
				\sum_{i=1}^n  f_i(\lambda)=	\sum_{i=1}^n \frac{1}{1+\lambda_i^2} \geq \kappa(\theta_0)  \textrm{ in }  \Big\{\lambda\in\mathbb{R}^n: \sum_{i=1}^n \arctan\lambda_i\geq \theta_0\Big\}. \nonumber
			\end{aligned}
		\end{equation} 
		The proof is now complete. 
	\end{proof}

\subsection{Critical phase case}

Due to the absence of concavity of the critical dHYM equation \eqref{Dirichlet-problem2-critical}, neither  \eqref{key-assumption2} nor  \eqref{key-assumption3} holds for this equation.  Hence the above  proof of gradient estimate   does not work in the critical phase case. 

In certain cases, we can prove the gradient estimate.
 Consider the equation
\begin{equation}
	\label{main-equ2-Hessian-Dirichlet-2}
	\begin{aligned}
		f(\lambda[\chi_u])=\theta \mbox{ in } \bar M, 
		\quad u=\varphi \mbox{ on } \partial M. 
	\end{aligned}
\end{equation}
For this purpose, 
we further assume 
that there is a constant $\sigma_0$ such that  
\eqref{elliptic-2} and \eqref{convex-levelset1}  
hold simultaneously for 
all $\sigma\in [\sigma_0, \sup_\Gamma f)$. 
In \eqref{main-equ2-Hessian-Dirichlet-2},  $\theta$ is a constant with
\begin{equation}
	\label{assump1-theta}
	\theta\in [\sigma_0,\sup_\Gamma f). \nonumber
\end{equation}

\subsubsection{Direct gradient estimate on certain K\"ahler manifolds}

\begin{theorem}
	\label{kahler1}
	Let $(M,\omega)$ be a compact K\"ahler manifold of nonnegative orthogonal
	bisectional curvature  possibly with smooth boundary $\partial M$. Suppose
	that there is a constant $\sigma_0$ such that  
	\eqref{elliptic-2} and \eqref{convex-levelset1}  
	hold simultaneously for 
	all $\sigma\in [\sigma_0, \sup_\Gamma f)$.  
	Suppose that  \eqref{main-equ2-Hessian-Dirichlet-2} admits a $\mathcal{C}$-subsolution $\underline{u}\in C^2(\bar M)$.
	Then for any admissible  solution $u\in C^{3}(M)\cap C^{1}(\bar M)$ to \eqref{main-equ2-Hessian-Dirichlet-2}, there is a   positive constant $C$ depending  on
	$|u|_{C^{0}(M)}$ and other known data under control such that
	\begin{equation}
		\label{gradientestimates}
		\begin{aligned}
			\sup_{ M}|\nabla u| \leq C (1+\sup_{\partial M} |\nabla u| ). \nonumber
		\end{aligned}
	\end{equation} 
\end{theorem}

\begin{proof}

Take $\phi = A e^{\eta}$ and $\eta = B[\underline{u} - u - \inf_M (\underline{u} - u)]$, where  $A$ and $B$ are positive constants to be determined later. 
As in the proof of Theorem \ref{thm1-gradient1}, assume that $e^{\phi} |\nabla u|^2$ achieves its maximum at an interior point $p \in M$. Choose local complex coordinates $z = (z^1, \dots, z^n)$ centered at $p$ such that at $p$, $g_{i\bar{j}} = \delta_{ij}$, $\mathfrak{g}_{i\bar{j}} = \lambda_i \delta_{ij}$, and $F^{i\bar{j}} = f_i \delta_{ij}$. In what follows, we focus our discussion at $p$. By the nonnegativity assumption on orthogonal bisectional curvature, we have
	\begin{equation}
		\label{wanyaolu1}
		\begin{aligned}
			\sum_{k,l}F^{i\bar i}R_{i\bar i k\bar l}u_{l}u_{\bar k}=\,&
			\sum_{k\neq i,l\neq i}F^{i\bar i}R_{i\bar i l\bar k}u_{l}u_{\bar k}+F^{i\bar i}R_{i\bar i i\bar i}|u_{i}|^2 
			\\
			\,&
			+\sum_{k\neq i}F^{i\bar i}R_{i\bar i i\bar k}u_{i}u_{\bar k}
			+\sum_{l\neq i} F^{i\bar i}R_{i\bar i l\bar i}u_{l}u_{\bar i} \\
			\geq \,& - \frac{C}{\epsilon} F^{i\bar i} |u_i|^2 -\frac{\epsilon}{2} |\nabla u|^2 \sum F^{i\bar i},
			\nonumber
		\end{aligned}
	\end{equation}
	where $\epsilon$ is a small positive constant  to be determined later. 
	Differentiating the equation, $F^{i\bar i} u_{i\bar i k}=-F^{i\bar i}\chi_{i\bar i k}$.
Together with  \eqref{gradient-47}, \eqref{gradient-49-proof} and  \eqref{gradient-45}, we can infer that
	\begin{equation}
		\label{guanjian5}
		\begin{aligned}
			0\geq \,& \mathcal{L}\phi +\mathcal{L}(\log |\nabla u|^2) 
			\geq 
			\phi(\mathcal{L}\eta+  F^{i\bar i} |\eta_i|^2)
			+\frac{1}{|\nabla u|^2}F^{i\bar i}|u_{i\bar k}|^2
			\\
			\,& 
			+ \frac{2}{|\nabla u|^2} \mathfrak{Re}(F^{i\bar i}u_k u_{i\bar k}\phi_{\bar i})  
			-\frac{C}{\epsilon |\nabla u|^2} F^{i\bar i} |u_i|^2 
			-\Big(\frac{C}{|\nabla u|}   +\frac{\epsilon}{2} \Big)   \sum F^{i\bar i}.
		\end{aligned}
	\end{equation}

	Applying Cauchy-Schwarz inequality and $\phi_i=\phi \eta_i$, we can derive
	\begin{equation}
		\label{guanjian4}
		\begin{aligned}
			\frac{2}{|\nabla u|^2}\mathfrak{Re}(F^{i\bar i}u_k u_{i\bar k}\phi_{\bar i})\geq
			-\phi \Big(\frac{4}{|\nabla u|^2}F^{i\bar i}|u_{i\bar k}|^2+\frac{1}{4}F^{i\bar i}|\eta_i|^2\Big).
		\end{aligned}
	\end{equation}
	Suppose $|\nabla u|$ is sufficiently large. Then
	\begin{equation}
		\begin{aligned}
			\frac{C}{ \epsilon |\nabla u|^2} F^{i\bar i} |u_i|^2 \leq   
			\frac{2C}{ \epsilon |\nabla u|^2}  F^{i\bar i}( \frac{1}{B^2}|\eta_i|^2 +|\underline{u}_i|^2)   
			\leq  \frac{1}{4}\phi F^{i\bar i} |\eta_i|^2+\frac{\epsilon}{2}   \sum F^{i\bar i}.  \nonumber
		\end{aligned}
	\end{equation}
	
	Let $B$ be large, and $A$ be small enough, such that $\phi\leq \frac{1}{16}$. Together with 
  \eqref{gradient-45}, \eqref{guanjian5} and \eqref{guanjian4}, this  
  yields that 
	\begin{equation}
		\label{guanjian123244442}
		\begin{aligned}
			0\geq \phi(\mathcal{L}\eta + \frac{1}{2}F^{i\bar i}|\eta_i|^2) 
			-\Big(\frac{C}{|\nabla u|} + \epsilon \Big)\sum F^{i\bar i}.   
		\end{aligned}
	\end{equation}

In the first case, by   Lemma \ref{lemma2-subsolution} we have 
	\begin{equation}
		\label{bbbbb3}
		\begin{aligned}
			\mathcal{L}(\underline{u}-u)\geq   \varepsilon \Big(\sum_{i=1}^n f_i+
			\big|\sum_{i=1}^n f_i\lambda_i \big|
			\Big). \nonumber
		\end{aligned}
	\end{equation} 
	By choosing   $0<\epsilon\ll 1$
	we obtain the upper bound of $|\nabla u|$.
	
	In the second case, by    Lemma \ref{lemma2-subsolution} we have 
	\begin{equation}
		\begin{aligned}
			f_{i} \geq   \varepsilon \Big(\sum_{i=1}^n f_i+
			\big|\sum_{i=1}^n f_i\lambda_i\big|
			\Big)
			\quad \mbox{ for all } 1\leq i\leq n. \nonumber
		\end{aligned}
	\end{equation} 
Fix $A, B, \epsilon$ as we chosen in the first considered case. 
Then one has
	\begin{equation}
		\begin{aligned}
				0\geq \,& \phi
				\Big(BF^{i\bar i}  (\mathfrak{\underline{g}}_{i\bar i}-   \mathfrak{g}_{i\bar i})+ \frac{B^2}{2}F^{i\bar i}|(\underline{u}-u)_i|^2
				\Big) 
		-\Big(\frac{C}{|\nabla u|} + \epsilon\Big)\sum F^{i\bar i}
		\\
		\geq \,& 
		B\phi
		\Big\{  F^{i\bar i} \mathfrak{\underline{g}}_{i\bar i}-\sum f_i\lambda_i    + \frac{B \varepsilon |\nabla(u-\underline{u})|^2}{2} 
		\Big(\sum F^{i\bar i} +
		\big|\sum f_i\lambda_i \big|
		\Big) \Big\} 
		-\Big(\frac{C}{|\nabla u|} + \epsilon \Big)\sum F^{i\bar i}.
		 \nonumber
		\end{aligned}
	\end{equation}
This gives $|\nabla u|\leq C'.$

\end{proof}

Apply this to the critical or hypercritical phase dHYM equation
\eqref{dHYM-equ3},  
 we obtain 

\begin{theorem}
	\label{kahler2-critical}
	Let $(M,\omega)$ be a compact K\"ahler manifold of nonnegative orthogonal
	bisectional curvature possibly  with smooth boundary.  
	Fix	$ \theta \in [(n-2)\frac{\pi}{2},n\frac{\pi}{2})$. 
Suppose   there is $\underline{u}\in C^2(\bar M)$ subject to \eqref{C-subsolution-dHYM}. 
	Then   any  solution $u\in C^{3}(M)\cap C^{1}(\bar M)$ to \eqref{dHYM-equ3} satisfies 
	\begin{equation} 
		\begin{aligned}
			\sup_{ M}|\nabla u| \leq C (1+\sup_{\partial M} |\nabla u| ). \nonumber
		\end{aligned}
	\end{equation} 
where $C$ is a positive constant depending  on
$|u|_{C^{0}(M)}$  and other known data.
\end{theorem}

\subsubsection{Quantitative boundary estimates}
The above proof relies crucially on the nonnegativity assumption on orthogonal bisectional curvature, and it seems that it does not work on general Hermitian manifolds. Fortunately, the blow-up argument provides an alternative approach. To implement this, we need to derive the quantitative boundary estimate for the Dirichlet problem 
\begin{equation}
	\label{main-equ2-Hessian-Dirichlet}
	\begin{aligned}
		f(\lambda[\chi_u])=\theta \mbox{ in } \bar M, 
		\quad u=\varphi \mbox{ on } \partial M. 
	\end{aligned}
\end{equation}
Furthermore, we assume that the boundary is  \textit{pseudoconcave}  
(Definition \ref{def1-pseudoconcave}).

	\begin{theorem}
		\label{thm1-bdy}
		Let $(M,\omega)$ be a compact Hermitian manifold with    smooth and \textit{pseudoconcave} boundary.
Suppose
		that there is a constant $\sigma_0$ such that  
		\eqref{elliptic-2} and \eqref{convex-levelset1}  
		hold simultaneously for 
		all $\sigma\in [\sigma_0, \sup_\Gamma f)$.  
Assume that the Dirichlet problem \eqref{main-equ2-Hessian-Dirichlet} admits an admissible subsolution $\underline{u}\in C^2(\bar M)$.
		Then for any  admissible solution  $u\in C^3(\bar M)\cap C^2(\bar M)$  to 	\eqref{main-equ2-Hessian-Dirichlet}, there is a uniform constant $C$ such that 
		\begin{equation}
			\begin{aligned} 	
				\sup_{\partial M} |\partial\overline{\partial} u| \leq  C\big(1+\sup_M|\nabla u| ^2\big).  \nonumber
		\end{aligned} \end{equation}
		
	\end{theorem}
	
	
	\begin{corollary}
		\label{coro-45}
		Under the assumptions of Theorem \ref{thm3-existence-critical}, any solution $u\in C^3(\bar M)\cap C^2(\bar M)$ to  \eqref{Dirichlet-problem2-critical} satisfies 
		\begin{equation}
			\begin{aligned} 	
				\sup_{\partial M} |\partial\overline{\partial} u| \leq  C\big(1+\sup_M|\nabla u| ^2\big).  \nonumber
		\end{aligned} \end{equation}
		
	\end{corollary}

	Denote $\sigma(z)$  the distance  from $z$ to $\partial M$ with respect to $\omega$. Define   
	\begin{equation} \label{M-delta}	\begin{aligned} 		M_\delta\equiv\{z\in M: \sigma(z)<\delta\},	\quad 
			\textrm{ and } \quad \Omega_{\delta}\equiv\{z\in M: |z|<\delta\}.
	\end{aligned} \end{equation} 
Fix a boundary point $z_0\in \partial M$. We choose local 
	complex coordinates 
	\begin{equation}
		\label{goodcoordinate1}
		\begin{aligned}
			(z^1,\cdots, z^n), \mbox{  } z^i=x^i+\sqrt{-1}y^i 
		\end{aligned}
	\end{equation} with origin at $z_0$
	in a neighborhood which we assume to be contained in
	$M_\delta$, 
	such that at the origin $z_0$ $(z=0)$,
	$g_{i\bar j}(0)=\delta_{ij}$, $\frac{\partial}{\partial x^{n}} $ is the interior normal to $\partial M$. 
	(Where and  hereafter we identify the boundary point  $z_0$ with $z=0$).
	For convenience, 
take
	\begin{equation}
		\label{t-coordinate}
		\begin{aligned}
			t^{2\alpha-1}=x^{\alpha}, \ t^{2\alpha}=y^{\alpha},\ 1\leq \alpha\leq n-1;\ t^{2n-1}=y^{n},\ t^{2n}=x^{n}. 
		\end{aligned}
	\end{equation} 
	
	Throughout this subsection, the Greek letters $\alpha, \beta$ run from $1$ to $n-1$.   
	Since $u-\varphi=0$ on $\partial M$, we can derive  
	\begin{equation}	\label{ineq2-bdy}	\begin{aligned}		|u_{t^k t^l}(z_0)|\leq C \quad \mbox{ for } k, l<2n.	\end{aligned} \end{equation} 

	In order to show Theorem \ref{thm1-bdy}, it suffices to prove 
	the following  Propositions:

	\begin{proposition}
		\label{proposition-quar-yuan2}  
		Under the assumptions of Theorem  \ref{thm1-bdy}, 
		any admissible solution $u\in  C^{2}(\bar M)$  to the Dirichlet problem \eqref{main-equ2-Hessian-Dirichlet} satisfies
		\begin{equation}
			\begin{aligned}
				\mathfrak{g}_{n\bar n}(z_0)
				\leq  C\Big(1 +  \sum_{\alpha=1}^{n-1} |\mathfrak{g}_{\alpha\bar n}(z_0)|^2\Big),  \,\,\forall z_0\in\partial M.  \nonumber
			\end{aligned}
		\end{equation}
		Here the constant $C$ depends on   $|u|_{C^0(\bar M)}$,    	$|\nabla u|_{C^0(\partial M)}$,
		$|\underline{u}|_{C^{2}(\bar M)}$, $\partial M$ up to third order derivatives 
		and other known data
		(but not on $\sup_{M}|\nabla u|$). 
		
	\end{proposition}

	\begin{proposition}
		\label{mix-general} 
		Under the assumptions of Theorem \ref{thm1-bdy}, any admissible solution $u\in C^3(M)\cap C^2(\bar M)$ to the  Dirichlet problem \eqref{main-equ2-Hessian-Dirichlet} satisfies 
		\begin{equation}
			\label{quanti-mix-derivative-00} 
			|\mathfrak{g}_{\alpha \bar n}(z_0)|\leq C\Big(1+\sup_{M}|\nabla u|\Big)
			\quad \mbox{ for any } z_0\in\partial M, 
		\end{equation}
		where $C$ a positive constant depending on $|\varphi|_{C^{3}(\bar M)}$, 
		$|\nabla u|_{C^0(\partial M)}$, 
		$|\underline{u}|_{C^{2}(\bar M)}$,  
		$\partial M$ up to third-order derivatives
		and other known data (but not on $\sup_{M}|\nabla u|$).
	\end{proposition}
	
	\begin{remark}
		Proposition \ref{mix-general} holds 
		for general complex manifolds;
	the pseudoconcavity of $\partial M$ is not required. 
	\end{remark}

\noindent
{\bf Proof of Proposition \ref{mix-general}.} 
Since the equation lacks concavity, the case 
differs from previous works (cf.~\cite{Guan1994The,Guan12a,Guan-Dirichlet,yuan2021cvpde,yuan-AnnPDE}), where the concavity assumption yields
$
F^{i\bar j}(\underline{\mathfrak{g}}_{i\bar j}-\mathfrak{g}_{i\bar j}) \geq 0.
$
In this paper, we use the term $\varepsilon |\sum f_i \lambda_i|$ in Lemma \ref{lemma2-subsolution} to control the problematic terms. 
	 
	Under the local coordinate \eqref{goodcoordinate1} with the origin at $z_0 \in\partial M$, 
	as in \eqref{t-coordinate} we set
	\begin{equation}
		\begin{aligned}
			t^{2\alpha-1}=x^{\alpha}, \ t^{2\alpha}=y^{\alpha},\ 1\leq \alpha\leq n-1;\ t^{2n-1}=y^{n},\ t^{2n}=x^n.  \nonumber
		\end{aligned}
	\end{equation} 
	By direct calculations, one derives  
	\begin{equation}
		\begin{aligned}
			(u_{x^k})_{\bar j} 
			=u_{\bar j x^k}+\overline{\Gamma_{kj}^l} u_{\bar l},  \quad
			(u_{y^k})_{\bar j}
			=u_{\bar j y^k}-{\sqrt{-1}}\overline{\Gamma_{kj}^l} u_{\bar l}, \nonumber
		\end{aligned}
	\end{equation}
	\begin{equation}
		\begin{aligned}
			(u_{x^k})_{i\bar j}   
			=	 	u_{i\bar j x^k}+\Gamma_{ki}^lu_{l\bar j}+\overline{\Gamma_{kj}^l} u_{i\bar l}, 
			\quad 
			(u_{y^k})_{i\bar j}  
			=u_{i\bar j y^k}
			+\sqrt{-1}	\big(\Gamma_{ki}^l u_{l\bar j}-\overline{\Gamma_{kj}^l} u_{i\bar l}\big).	\nonumber  	
		\end{aligned} 
	\end{equation}

	We set
	\begin{equation}
		\label{barrier1}
		\begin{aligned}
			w= (\underline{u}-u)
			- t\sigma
			+N\sigma^{2}   \quad \mbox{  in  } \Omega_{\delta}.  \nonumber
		\end{aligned}
	\end{equation}
	Here $N$ is a positive constant to be determined, $\delta$ and $t$ are small enough such that   
	\begin{equation}
		\label{bdy1}
		\begin{aligned}
			\mbox{  $\sigma$ is smooth, }
			\frac{1}{4} \leq |\nabla\sigma|\leq 2,  \,\,
			|\mathcal{L}\sigma | \leq   C_\sigma\sum_{i=1}^n f_i 
			\quad \mbox{ in }  \Omega_{\delta},
		\end{aligned}
	\end{equation} 
	\begin{equation}
		\label{yuanbd-11}
		\begin{aligned}
			N\delta-t\leq 0, \mbox{ }	 \max\{|2N\delta-t|, t\}
			\leq \frac{\varepsilon}{32C_\sigma},
		\end{aligned}
	\end{equation}
	for some  constant $C_\sigma>0,$
	where  
	$\varepsilon$ is the constant asserted in Lemma \ref{lemma1-subsolution}. 
	Clearly,   in  $\Omega_{\delta}$, $w\leq 0$ and
	\begin{equation}	\begin{aligned}
			\mathcal{L}w
			= F^{i\bar j}(\mathfrak{\underline{g}}_{i\bar j}-\mathfrak{g}_{i\bar j}) 	+2NF^{i\bar j}\sigma_i\sigma_{\bar j}	+(2N\sigma-t)\mathcal{L}\sigma.
		\end{aligned}
	\end{equation}

	Define the tangential operator on the boundary
	\begin{equation}
		\label{tangential-oper-general1}
		\begin{aligned} 
			\mathcal{T}=\nabla_{\frac{\partial}{\partial t^{\alpha}}}- \widetilde{\eta}\nabla_{\frac{\partial}{\partial x^n}}, 
			\mbox{ for each fixed }
			1\leq \alpha< 2n,  \nonumber
		\end{aligned}
	\end{equation}
	where $\widetilde{\eta}= {\sigma_{t^{\alpha}}}\big/{\sigma_{x^n}}$. 
	One has $\mathcal{T}(u-\varphi)=0$ on $\partial M\cap \bar\Omega_\delta$. 
	By 
	$\widetilde{\eta}(0)=0$ one derives $|\widetilde{\eta}|\leq C'|z|$ on $\bar\Omega_\delta$. 
	Since  $(u-\varphi)\big|_{\partial M}=0$  we obtain
	$\mathcal{T}(u-\varphi)\big|_{\partial M}=0$. Together with the boundary gradient estimate contained in \eqref{key-14-yuan3},
	one has
	\begin{equation}\label{bdr-t}\begin{aligned}
			|(u-\varphi)_{t^{\alpha}}|\leq C|z|
			\quad  \mbox{ on } \partial M\cap\bar \Omega_\delta,
			\mbox{  } \forall 1\leq \alpha<2n. 
		\end{aligned}
	\end{equation}

	Denote $K=1+\sup_{M} (|\nabla u|^{2}+|\nabla (\underline{u}-u)|^{2}).$
	Take   
	\begin{equation}
		\label{Phi-def1}
		\begin{aligned}
			\Phi=\pm \mathcal{T}(u-\varphi)+\frac{1}{\sqrt{K}}(u_{y^{n}}-\varphi_{y^{n}})^2 \quad \mbox{ in } \Omega_\delta.  \nonumber
		\end{aligned}
	\end{equation}
	Combining Cauchy-Schwarz inequality and 	$u_{x^n}=2u_n+\sqrt{-1}u_{y^n}$, 
as in \cite{yuan-AnnPDE} we obtain
	\begin{equation}
		\label{yuan-1}
		\begin{aligned}
			\mathcal{L}\Phi \geq 
			-C_{\Phi}  \sqrt{K}  \sum_{i=1}^n f_i  - C_{\Phi}  \sum_{i=1}^n f_i|\lambda_i|
			\quad  \mbox{ on } \Omega_{\delta}. 
		\end{aligned}
	\end{equation}

	By straightforward computations and \cite[Proposition 2.19]{Guan12a}, 
	 there is an index $r$  with $1\leq r\leq n$ such that
	\begin{equation}
		\label{inequ-buchong1}
		\begin{aligned}
			\mathcal{L} \Big(\sum_{\tau<n}|(u-\varphi)_{\tau}|^2 \Big)  
			\geq  
			\frac{1}{4}\sum_{i\neq r} f_{i}\lambda_{i}^{2}
			-C_1\sqrt{K} \Big( \sum_{i=1}^n f_{i} +\sum_{i=1}^n f_{i}|\lambda_{i}| \Big). 
			\nonumber
		\end{aligned}
	\end{equation}

Applying Cauchy-Schwarz inequality to \eqref{inequality2-bdy-esti},  we can derive   
	\begin{equation}
		\label{inequality1-bdy-esti}
		\begin{aligned} 
			\sum f_i |\lambda_i|
 		=\,& \sum_{i=1}^n f_i\lambda_i-2\sum_{\lambda_i<0} f_i\lambda_i	=  2\sum_{\lambda_i\geq 0} f_i\lambda_i-\sum_{i=1}^n f_i\lambda_i	
 		\\ 
			\leq  \,&
			\epsilon \sum_{i\neq r} f_i \lambda_i^2+   \epsilon^{-1}  \sum f_i  + \big|\sum_{i=1}^n f_i \lambda_i\big|, \quad \forall \epsilon>0. 
		\end{aligned}
	\end{equation}   
	
	The local barrier function in $\Omega_\delta$ is as follows:
	\begin{equation}
		\label{Psi}
		\begin{aligned} 
			\widetilde{\Psi} =A_1 \sqrt{K}w -A_2 \sqrt{K} |z|^2 + A_3 \Phi+ \frac{1}{\sqrt{K}} \sum_{\tau<n}|(u-\varphi)_{\tau}|^2.   \nonumber
		\end{aligned}
	\end{equation}
	Putting the above inequalities together,  
	we obtain in $\Omega_\delta$ 
	\begin{equation}
		\label{bdy-main-inequality}
		\begin{aligned}
			\mathcal{L}\widetilde{\Psi} \geq \,&
			A_1 \sqrt{K}  F^{i\bar j}(\mathfrak{\underline{g}}_{i\bar j}-\mathfrak{g}_{i\bar j})   
			+ 2A_1N \sqrt{K} F^{i\bar j}\sigma_i \sigma_{\bar j} 
			-(C_1+A_3 C_\Phi ) \big|\sum f_i\lambda_i\big|	
			\\   
			-  \Big( A_2 \,& +A_3C_\Phi  +A_1C_\sigma |2N\sigma-t|
			+4(C_1+A_3C_\Phi)^2 +\frac{C_1}{\sqrt{K}} \Big) \sqrt{K}\sum_{i=1}^n f_i.
		\end{aligned}
	\end{equation}
	Here we set $\epsilon=\frac{1}{4\sqrt{K}(A_3C_
		\Phi+C_1)}$ in \eqref{inequality1-bdy-esti}.

In order to prove Proposition \ref{mix-general}, it suffices to prove
	the following lemma.
	\begin{lemma}
		There are constants $A_1\gg A_2\gg A_3^2\gg1$,  $0<\delta\ll1$, $N\gg1$ such that  $\widetilde{\Psi}(0)=0$,
		$\widetilde{\Psi}\big|_{\partial {\Omega_\delta}}\leq 0$, and 
		\begin{equation}
			\label{mainiequality-1} \mathcal{L}\widetilde{\Psi}> 0 \quad \mbox{ on } \Omega_\delta.
		\end{equation}
		
	\end{lemma}

	\begin{proof}
		Obviously $\widetilde{\Psi}(0)=0$.
		Using 
		\eqref{bdr-t},  $\mathcal{T}(u-\varphi)\big|_{\partial M}=0$ and $w\leq 0$  in  $\Omega_{\delta}$, we can infer that 
		$\widetilde{\Psi}\big|_{\partial {\Omega_\delta}}\leq 0$.
		Next we will prove \eqref{mainiequality-1}.
		
		   In the first case, by Lemma \ref{lemma2-subsolution} we have 
		\begin{equation}
			\begin{aligned}
				F^{i\bar j}(\underline{\mathfrak{g}}_{i\bar j}-\mathfrak{g}_{i\bar j})
				\geq \varepsilon F^{i\bar j}g_{i\bar j}+\varepsilon 
				\big|F^{i\bar j}\mathfrak{g}_{i\bar j}\big|.  \nonumber
			\end{aligned}
		\end{equation}
		Furthermore, by \eqref{yuanbd-11} we see that $C_\sigma |2N\sigma-t| \leq \frac{\varepsilon}{32}.$
		From \eqref{bdy-main-inequality} we know that \eqref{mainiequality-1} holds if $A_1\gg A_3^2\gg1$ and $A_1\gg A_2\gg1$.

		In the remaining case, by Lemma \ref{lemma2-subsolution}
		we have
		\begin{equation}
			\begin{aligned}
				F^{i\bar j}\geq \varepsilon (F^{p\bar q}g_{p\bar q}+	\big|F^{p\bar q}\mathfrak{g}_{p\bar q}\big|)g^{i\bar j}.
				\nonumber
			\end{aligned}
		\end{equation} 
		From \eqref{bdy1}, we have $|\nabla \sigma|\geq\frac{1}{4}$ in $\Omega_\delta$, and then 	
		\begin{equation}		
			\label{bbvvv}		
			\begin{aligned}			F^{i\bar j}\sigma_i \sigma_{\bar j} \geq \frac{ \varepsilon }{16}  \Big(\sum_{i=1}^n f_i +\big|\sum_{i=1}^nf_i \lambda_i\big| \Big)
				\quad \mbox{ on } \Omega_\delta  \nonumber		\end{aligned} 	
			\end{equation}
		for sufficiently small $\delta>0$. 
		From \eqref{bdy-main-inequality} and  \eqref{yuanbd-11},  
	we get
		\begin{equation}  		
			\label{bdy-main-inequality-2}
			\begin{aligned}
				\mathcal{L}\widetilde{\Psi}  
				\geq \,& 
				\frac{A_1N \varepsilon}{8}  
				\sqrt{K}  
				\Big(\sum_{i=1}^n f_i+\big|\sum_{i=1}^nf_i \lambda_i\big| \Big)
				-(C_1+A_3 C_\Phi +A_1\sqrt{K}) \big|\sum_{i=1}^nf_i \lambda_i\big|
				\\\,&
				- \Big(A_1|\mathfrak{\underline{g}}|+ A_2+A_3C_\Phi  + \frac{A_1 \varepsilon }{32}
				+4(C_1+A_3C_\Phi)^2 +\frac{C_1}{\sqrt{K}} \Big) \sqrt{K}\sum_{i=1}^n f_i 
				>0 \nonumber
			\end{aligned}
		\end{equation} 
		on $\Omega_\delta$,
		provided $A_1\gg A_3^2\gg1$,  $A_1\gg A_2\gg1$,    $0<\delta\ll1$ and $N\varepsilon\gg 1$.

	\end{proof}

	\noindent
	{\bf Proof of Proposition \ref{proposition-quar-yuan2}.}  
	Near $z_0\in\partial M$, we choose the local complex coordinate \eqref{goodcoordinate1} with origin at $z_0$. In what follows, the discussion will be given at $z_0$. 
	Define
	\begin{equation}
		\begin{aligned}
			{A}(R) =
			\begin{pmatrix}
				\mathfrak{{g}}_{\alpha\bar \beta} &\mathfrak{g}_{\alpha\bar n}\\
				\mathfrak{g}_{n\bar \beta}& R  \nonumber
			\end{pmatrix},
			\quad 
			B(R)=	\begin{pmatrix}
				\mathfrak{\underline{g}}_{\alpha\bar \beta}  &\mathfrak{g}_{\alpha\bar n}\\
				\mathfrak{g}_{n\bar \beta}& R 
			\end{pmatrix}.
		\end{aligned}
	\end{equation} 
	The pseudo-concavity assumption on boundary and the subsolution assumption  together imply  
	\begin{equation}
		\label{psedo-concavity2}
		A(R)\geq B(R).
	\end{equation} 

	Denote $\omega'=\sqrt{-1}g_{\alpha\bar\beta}\,\dd  z^{\alpha}
	\wedge \dd \bar z^\beta$ 
	and $	\underline{\lambda}'=(\underline{\lambda}'_1,\cdots,\underline{\lambda}'_{n-1})	\equiv  \lambda_{\omega'}( \underline{\mathfrak{g}}_{\alpha\bar\beta}).$
	The convexity of the level set $\partial\Gamma^{\sigma}$ 
	implies that there is a small positive uniform constant $\varepsilon_1$ and a positive uniform constant $R_{\varepsilon_1}$ such that 
	\begin{equation}
		\begin{aligned}
			f(\underline{\lambda}'_1-\varepsilon_1, \cdots, \underline{\lambda}'_{n-1}-\varepsilon_1, R_{\varepsilon_1}) \geq f(\lambda[\chi_{\underline{u}}]).  \nonumber
		\end{aligned} 
	\end{equation}
Pick  $\epsilon=\frac{ \varepsilon_1}{2}$ 
	in \cite[Lemma 3.12]{yuan-AnnPDE}
	and then take
	\begin{equation}
		\label{def1-R-c-2}
		\begin{aligned}
			R_c \equiv 
			\frac{2(2n-3)}{ \varepsilon_1}\sum_{\alpha=1}^{n-1} | \mathfrak{g}_{\alpha\bar n}|^2 	 	  
			+ (n-1)  \sum_{\alpha=1}^{n-1}|{\underline{\lambda}_\alpha'}| 
			+{n(n-1) \varepsilon_1}+ R_{\varepsilon_1}. \nonumber
		\end{aligned}
	\end{equation} 
	According to \cite[Lemma 3.12]{yuan-AnnPDE},
	the eigenvalues  
	of ${B}(R_c)$
	behave like
	\begin{equation}
		\label{lemma12-yuan-2}
		\begin{aligned}
			\lambda_{\alpha}[{B}(R_c)]\geq   (\underline{\lambda}'_{\alpha}-{\varepsilon_1}/{2}), \,\, 1\leq  \alpha\leq  n-1, 	  
			\quad 
			\lambda_{n}[{B}(R_c)]\geq  R_c. \nonumber
		\end{aligned}
	\end{equation}
	Plugging the above inequalities into \eqref{psedo-concavity2}, 
	we get 
	\begin{equation}
		\begin{aligned}
			f(\lambda[A(R_c)]) \geq f(\lambda[B(R_c)]) > f(\lambda[\chi_{\underline{u}}])\geq \psi=f(\lambda[A(\mathfrak{g}_{n\bar n})]), \nonumber
		\end{aligned}
	\end{equation}
	which yields $\mathfrak{g}_{n\bar n}< R_c.$ 

	\medskip
	
		\section{Global second  estimate for critical \textrm{{d}HYM} equation} 
	\label{sec-5}

	\begin{theorem}
		\label{thm2-second-order}
			Fix a constant $\theta\in [(n-2)\frac{\pi}{2}, \frac{\pi}{2}).$
		Let $u\in C^4(M)\cap C^2(\bar M)$ be a solution to \eqref{dHYM-equ3}.
		 Suppose   there is $\underline{u}\in C^2(\bar M)$  satisfying \eqref{C-subsolution-dHYM}.
		Then there is a uniform constant $C$ such that 
		\begin{equation}
			\label{second-global}
			\sup_{M} |\partial\overline{\partial}u| \leq C\Big(1+\sup_{M}|\nabla u|^2+\sup_{\partial M} |\partial\overline{\partial}u|\Big). \nonumber
		\end{equation}
		
	\end{theorem}

	\begin{proof}
		Denote $\lambda(\mathfrak{g})=(\lambda_1,\cdots,\lambda_n)$. Assume  $\lambda_{1}:  M\rightarrow \mathbb{R}$ is the largest eigenvalue and $\lambda_1\geq  \lambda_2\geq \cdots\geq \lambda_n$ at each point. 
		We consider the quantity 
		\begin{equation}
			\label{gqy-81}
			\begin{aligned}
				Q\equiv\lambda_{1}e^{H},
			\end{aligned}
		\end{equation}
		where the test function has the form
		$	H=\phi(|\nabla u|^{2})+\varphi(u-\underline{u}).$ 
		Here  \begin{equation}
			\label{def1-K}
			\begin{aligned} 
				\phi(t)=-\frac{1}{2}\log  (1-\frac{t}{2K}), 
				\,\,
				K=1+\sup_{M}  \left(|\nabla u|^{2}+ |\nabla (u-\underline{u})|^{2}\right) 
			\end{aligned}
		\end{equation} 
		is the function used in \cite{HouMaWu2010},     
		and  $\varphi:[\inf_{M} (u-\underline{u}),+\infty) \rightarrow \mathbb{R}$ is the function with 	$$\varphi(x)=\frac{C_{*}}{1+x -\inf_{M} (u-\underline{u})},$$   
		where  $C_{*}\geq  1$   
		is a large constant to be chosen later.
		It is easy to verify that 
		\begin{equation}
			\label{Prop1-Phi-Psi}
			\begin{aligned}
				\phi''=2\phi'^{2}, \quad
				 (4K)^{-1}<\phi' < (2K)^{-1} \mbox{ for } t\in [0,K],
			\end{aligned}
		\end{equation} 
		\begin{equation}
			\label{Prop2-Phi-Psi}
			\begin{aligned}
				\varphi'(x)=-\frac{ C_{*}}{(1+x -\inf_{M} (u-\underline{u}))^{2}}, \quad 
				\varphi''(x)= \frac{2 C_{*}}{(1+x -\inf_{M} (u-\underline{u}))^{3}}.
			\end{aligned}
		\end{equation} 
		
		Suppose $Q$ achieves its maximum at $z_0\in M$. 
		It suffices to prove that at $z_0$
		\begin{equation}
			\label{maingoal-2nd}
			\begin{aligned}
				\lambda_1  \leq  CK.  
			\end{aligned}
		\end{equation} 
		We choose  local coordinates $z=(z^{1},\cdots,z^{n})$ with origin at $z_0$, so that at the origin
		$$g_{i\bar j}=\delta_{ij} \quad \textrm{ and } \quad \mathfrak{g}_{i\bar j}=\delta_{ij}\lambda_{i}.$$
	 For the dHYM equation, by \cite{Spruck-book1} 
	 we have at $z_0$
		\begin{equation}
			\label{key2-3order}
			\begin{aligned}
				F^{i\bar j}=\frac{\delta_{ij}}{1+\lambda_i^2},
				\quad 
				F^{i\bar j,k\bar l}=
				\begin{cases}
					 -\frac{\lambda_i+\lambda_j}{(1+\lambda_i^2)(1+\lambda_j^2)}  & \textrm{ if } i=l, j=k; \\
					 0 & \textrm{ otherwise}.
				\end{cases} 
			\end{aligned}
		\end{equation}

		Denote 	$A=\{A^i_{j}\}=\{g^{i\bar q }\mathfrak{g}_{j\bar q}\}$.
		Since the eigenvalues  need not be distinct at $z_0$, the quantity
		$Q$ may only
		be continuous.
		In order to use maximum principle, we employ the perturbation argument of \cite{Gabor}.
		Let $B$ be a
		diagonal matrix $B^{p}_{q}$ with real entries with $B^{1}_{1}=0$, $B^{n}_{ n}>2 B^{2}_{ 2}$ 
		and
		$B^n_n<B^{n-1}_{ n-1}<\cdots<B^{2}_{ 2}<0$  being small.
		Define the matrix $ \widetilde{A}=A+B$ with the eigenvalues $ \widetilde{\lambda}=( \widetilde{\lambda_{1}},\cdots, \widetilde{\lambda_n})$.
		At the origin, $ \widetilde{\lambda_{1}}=\lambda_{1}$, $\widetilde{\lambda_{i}}=\lambda_{i}+B^{i}_{ i}\mbox{ for } i\geq 2$
		and the eigenvalues of $\widetilde{A}$ define $C^{2}$-functions near the origin.
		
		In what follows,
		the discussion will be given at the origin. 
		Following some trick from \cite{Gabor}, as in \cite{yuan-AnnPDE} we can verify that  
		\begin{equation}
			\label{key11}
			\begin{aligned}
				0\geq  \,&
				\frac{1}{2}\phi'F^{i\bar i} \left(|u_{ki}|^{2}+|u_{k\bar i}|^{2}\right) 
				+\varphi'\mathcal{L}(u-\underline{u})
				+\phi'' F^{i\bar i}|(|\nabla u|^{2})_{i}|^{2}
				+\varphi'' F^{i\bar i}|(u-\underline{u})_{i}|^{2}  
				\\ \,& 
				-\frac{F^{i\bar j,l\bar m }\mathfrak{g}_{i\bar j1}\mathfrak{g}_{l\bar m\bar 1}}{\lambda_1}
				-F^{i\bar i}\frac{|\widetilde{\lambda_{1}}_{,i}|^2}{\lambda_1^2}   
				+2\mathfrak{Re} \Big( F^{i\bar i}\bar T^{1}_{1i}\frac{\widetilde{\lambda_{1}}_{,i}}{\lambda_1} \Big)    -C_5 \sum F^{i\bar i}.
			\end{aligned}
		\end{equation} 	 
	For self-containedness, below we present  details.
		Note that $\widetilde{Q}=\widetilde{\lambda_{1}}e^{H}$ also achieves its maximum at the same
		point $z_{0}$.  
		Then  
		\begin{equation}
			\label{mp1} 
			\begin{aligned}
				\frac{\widetilde{\lambda_{1}}_{,i}}{\lambda_{1}}+H_{i}=0,
				\quad 	\frac{\widetilde{\lambda_{1}}_{,i\bar i}}{\lambda_{1}}
				-\frac{|\widetilde{\lambda_{1}}_{,i}|^{2}}{\lambda_{1}^{2}}
				+H_{i\bar i}\leq  0. 
			\end{aligned} 
		\end{equation}
			Moreover,
		the identity \eqref{mp1} implies that
		for any   index $1\leq  i\leq  n$,
		\begin{equation}
			\label{zhuo22}
			\begin{aligned}
				-\frac{|\widetilde{\lambda_{1}}_{,i}|^2}{\lambda_1^2} 
				\geq   
				-2\varphi'^{2}  |(u-\underline{u})_{i}|^{2}-2\phi'^{2}  |(|\nabla u|^{2})_{i}|^{2},
			\end{aligned}
		\end{equation}
	and, for any  $\epsilon>0$ 
	we have 
	\begin{equation}
		\label{key119111-2}
		\begin{aligned}
			\frac{ |\widetilde{\lambda_{1}}_{,i}|}{\lambda_1}	 
			\leq   
			\frac{1}{ 2\epsilon}  
			+
			\frac{\epsilon}{2} \phi' \sum_{k=1}^n (|(u_{k i}|^2 +|u_{\bar k i} |^2)
			+ |\varphi' (u-\underline{u})_i|,
			 \,\,
			1\leq  i\leq  n.	 
		\end{aligned}
	\end{equation}  	
		
		By straightforward calculations, one obtains
		\begin{equation}
			\label{mp2}
			\begin{aligned}
				\widetilde{\lambda_{1}}_{,i} \,& =\mathfrak{g}_{1\bar 1 i}+(B^{1}_{1})_{i},   
			\end{aligned}
		\end{equation} 
 	and  
		\begin{equation} 
			\label{gqy-43}
			\begin{aligned} 
			\widetilde{\lambda_{1}}_{,i\bar i}
				=  \,&
				\sum_{k>1} \frac{|\mathfrak{g}_{k \bar 1 i}|^{2}
					+|\mathfrak{g}_{1\bar k i}|^{2}}{\widetilde{\lambda_{1}}
					-\widetilde{\lambda_{k}}}
				+2\mathfrak{Re} \sum_{k>1} \frac{\mathfrak{g}_{k\bar 1 i}(B^{1}_{ k})_{\bar i}
					+ \mathfrak{g}_{1\bar k i}(B^{k}_{1})_{\bar i}}{\widetilde{\lambda_{1}}-\widetilde{\lambda_{k}}} 
			 \\\,&
				+ \mathfrak{g}_{1\bar 1 i\bar i }
				-(B^{1}_{1})_{i \bar i}   
				+\widetilde{\lambda_{1}}^{pq,rs}(B^{p}_{ q})_{i}(B^{r}_{ s})_{\bar i}, 
				\nonumber
 			\end{aligned}
		\end{equation} 
		where
		$\widetilde{\lambda}_{1}^{pq,rs}=(1-\delta_{1p})\frac{\delta_{1q}\delta_{1r}\delta_{ps}}{\widetilde{\lambda}_{1}- \widetilde{\lambda}_{p}}
		+ (1-\delta_{1r})\frac{\delta_{1s}\delta_{1p}\delta_{rq}}{\widetilde{\lambda}_{1}-\widetilde{\lambda}_{r}}, $
		see e.g. \cite{Spruck-book1}.
		
		We need to estimate $\widetilde{\lambda_{1}}-\widetilde{\lambda_{p}}$ near the origin for $p>1$.
		Since $\sum \widetilde{\lambda_{i}} > \sum_{k=1}^{n} B^{k}_{k}$, and then
		$|\widetilde{\lambda_{i}}|\leq  (n-1)\widetilde{\lambda_{1}} +  \sum_k |B^{k}_{k}| \mbox{ for all } i$. We assume $\widetilde{\lambda}_1$ is large such that
		$\widetilde{\lambda}_1\geq  \sum |B^{k}_{k}|$, hence
		$(\widetilde{\lambda_{1}}-\widetilde{\lambda_{k}})^{-1}\geq  ((n+1)\widetilde{\lambda}_1)^{-1}$ for $k>1$. 
		On the other hand,  
		$(\widetilde{\lambda_{1}}-\widetilde{\lambda_{k}})^{-1}\leq  2(-B_{n}^n)^{-1}$ for $k>1$. 
		Using the Cauchy-Schwarz inequality,  as in \cite{Gabor} 
		 we deduce
		\begin{equation}
			\label{xp1}
			\begin{aligned}
				\widetilde{\lambda_{1}}_{,i\bar i} \geq  
				\,& 	\mathfrak{g}_{1\bar 1 i \bar i}	+\frac{1}{2(n+1)\lambda_{1}}\sum_{k>1} (|\mathfrak{g}_{k\bar 1 i}|^{2}+|\mathfrak{g}_{1\bar k i}|^{2})-1,
			\end{aligned}
		\end{equation} 
		when  $B$ is chosen sufficiently small. 
		Moreover, we have the elementary inequality
		\begin{equation}
			\label{inequ5-elementary}
			\begin{aligned}
				\frac{1}{(n+1)\lambda_1^2} \sum_{k>1} F^{i\bar i}
				|\mathfrak{g}_{1 \bar k i} |^2 
				+\frac{2}{\lambda_1}  \mathfrak{Re}(F^{i\bar i}\bar T^{j}_{1i}\mathfrak{g}_{1\bar j i}) \geq  \frac{2}{\lambda_1}  \mathfrak{Re}(F^{i\bar i}\bar T^{1}_{1i}\mathfrak{g}_{1\bar 1 i}) -C_1\sum F^{i\bar i}.
			\end{aligned}
		\end{equation}

		Differentiating the equation \eqref{dHYM-equ3}  twice (using the covariant derivative), we get
		\begin{equation}
			\label{diff-equ1}
			\begin{aligned}
				F^{i\bar i}\mathfrak{g}_{i\bar i l}  =0,   
				\quad 
				F^{i\bar i}\mathfrak{g}_{i\bar i 1\bar 1}
				=-F^{i\bar j,l\bar m }\mathfrak{g}_{i\bar j1}\mathfrak{g}_{l\bar m\bar 1}. 
			\end{aligned}
		\end{equation}
		Then 	by the standard formula \eqref{deco1},
 we have
		\begin{equation}
			\label{mp3}
			\begin{aligned}
				F^{i\bar i}\mathfrak{g}_{1\bar 1 i\bar i} 
				\geq   
				-F^{i\bar j,l\bar m }\mathfrak{g}_{i\bar j1}\mathfrak{g}_{l\bar m\bar 1} 
				+ 2\mathfrak{Re}(F^{i\bar i}\bar T^{j}_{1i}\mathfrak{g}_{1\bar j i}) 
				-C_2\lambda_1 \sum F^{i\bar i}.    
			\end{aligned}
		\end{equation}

		From   \eqref{xp1}, \eqref{inequ5-elementary}, \eqref{mp3} and \eqref{mp2}, we conclude that 
		\begin{equation}
			\label{gblq-C90}
			\begin{aligned}
				\mathcal{L} (\log \widetilde{\lambda_{1}})  
				\geq   
				-F^{i\bar i}\frac{|\widetilde{\lambda_{1}}_{,i}|^2}{\lambda_1^2}  -\frac{F^{i\bar j,l\bar m }\mathfrak{g}_{i\bar j1}\mathfrak{g}_{l\bar m\bar 1}}{\lambda_1} 
				+2\mathfrak{Re} \Big( F^{i\bar i}\bar T^{1}_{1i}\frac{\widetilde{\lambda_{1}}_{,i}}{\lambda_1} \Big)
				-C_3\sum F^{i\bar i}.
			\end{aligned}
		\end{equation}  
		
		The straightforward computations (cf.   \eqref{gradient-47}, \eqref{diff-equ1}) yield
		\begin{equation}	
			\label{L-gradient1}	
			\begin{aligned}
				\mathcal{L}(|\nabla u|^2) 	 
				= 	F^{i\bar i} (  |u_{ki} |^2  +|u_{ i\bar k}|^2 )   -2\mathfrak{Re}\{ F^{i\bar i}T^{l}_{ik} u_{\bar k} u_{l\bar i}\} 	
				- 2\mathfrak{Re}\{ F^{i\bar i}\chi_{i\bar i  k}u_{\bar k}\} 	+F^{i\bar i} R_{i\bar i k\bar l}u_{l}u_{\bar k}, \nonumber
			\end{aligned}
		\end{equation} 
		\begin{equation}
			\label{L1-phi}	
			\begin{aligned}
				\mathcal{L}(H) 
				\geq  \,&  
				\frac{1}{2}\phi' F^{i\bar i} \Big(|u_{ki}|^{2}+|u_{k\bar i}|^{2}\Big) 
				+\varphi'\mathcal{L}(u-\underline{u})
				+\phi'' F^{i\bar i}|(|\nabla u|^{2})_{i}|^{2}
				\\\,&
				+\varphi'' F^{i\bar i}|(u-\underline{u})_{i}|^{2}  -C_4\sum F^{i\bar i}.
			\end{aligned}
		\end{equation} 
		Combining  \eqref{gblq-C90} and \eqref{L1-phi},   we derive \eqref{key11},  as required. 
		
		In what follows, we give the proof of   
		\eqref{maingoal-2nd}. 
By \eqref{key2-3order}, we obtain
\begin{equation}
	\label{sLg-3rd}
	\begin{aligned}
		-F^{i\bar j,l\bar m }\mathfrak{g}_{i\bar j1}\mathfrak{g}_{l\bar m\bar 1}  
		=\sum_{i,j=1}^n \frac{\lambda_i+\lambda_j}{(1+\lambda_i^2)(1+\lambda_j^2)}
		|\mathfrak{g}_{i\bar j1}|^2.
		\nonumber
	\end{aligned}
\end{equation} 
Together with 
$\lambda_i+\lambda_j\geq 0$ for any $ i\neq j$, this  implies
		\begin{equation}
			\label{erjieqiudao1-0} 
			\begin{aligned}
		 	-F^{i\bar j,l\bar m }\mathfrak{g}_{i\bar j1}\mathfrak{g}_{l\bar m\bar 1}
				\geq  
				\sum_{i=2}^n \frac{\lambda_i+\lambda_1}{(1+\lambda_i^2)(1+\lambda_1^2)}
				|\mathfrak{g}_{i\bar 11}|^2
				+\sum_{i=1}^n \frac{2\lambda_i}{(1+\lambda_i^2)^2}|\mathfrak{g}_{i\bar i 1}|^2. 
			\end{aligned}
		\end{equation}  
		As treated in \cite{Fu-Yau-Zhang2-2026}, by \eqref{diff-equ1} and  $\lambda_1\geq \cdots\geq \lambda_{n-1}>0$, 
	we can derive 
		\begin{gather*}
			\sum_{i=1}^n \frac{\lambda_i\, |\mathfrak{g}_{i\bar i 1}|^2 }{(1+\lambda_i^2)^2}
			\geq \Big(\sum_{i=1}^{n-1} \lambda_i^{-1}
			\Big)^{-1} \big|\sum_{i=1}^{n-1}\frac{\mathfrak{g}_{i\bar i 1}}{1+\lambda_i^2}\big|^2 +\lambda_n 
			\big|\sum_{i=1}^{n-1}\frac{\mathfrak{g}_{i\bar i 1}}{1+\lambda_i^2}\big|^2
			\geq 0. 
		\end{gather*}
	These  inequalities follow  from 
	 the elementary inequality
	 $ \sum_{i=1}^{n-1}a_{i} \sum_{j=1}^{n-1} b_j\geq \sum_{i=1}^{n-1}a_i b_i,$ $\forall a_i, b_j\geq 0$ and $\sigma_{n-1}(\lambda)\geq 0$ (\cite[Lemma 2.1]{Wang2014Yuan-AJM}), respectively.
	Consequently,
		\begin{equation}
			\begin{aligned}
				\,&
	 	-\frac{F^{i\bar j,l\bar m }\mathfrak{g}_{i\bar j1}\mathfrak{g}_{l\bar m\bar 1}}{\lambda_1}
		 	-F^{i\bar i}\frac{|\widetilde{\lambda_{1}}_{,i}|^2}{\lambda_1^2}  
				\geq 
				\sum_{i=2}^n \frac{\lambda_1+\lambda_i}{\lambda_1 (1+\lambda_i^2)(1+\lambda_1^2)}
				|\mathfrak{g}_{i\bar 11}|^2
					-F^{i\bar i}\frac{|\widetilde{\lambda_{1}}_{,i}|^2}{\lambda_1^2} 
					\\
				\geq \,& 
				\frac{\lambda_1\lambda_n}{1+\lambda_1^2} 
				F^{n\bar n}\frac{|\mathfrak{g}_{n\bar 11}|^2}{\lambda_1^2}
				-F^{1\bar 1}\frac{|\widetilde{\lambda_{1}},_1|^2}{\lambda_1^2}  
				+	
				\frac{\lambda_1^2}{	1+\lambda_1^2}
				\sum_{i=2}^n 	F^{i\bar i} \frac{|\mathfrak{g}_{i\bar 11}|^2 }{\lambda_1^2}
				- \sum_{i=2}^n
				F^{i\bar i}\frac{|\widetilde{\lambda_{1}}_{,i}|^2}{\lambda_1^2}.
			\end{aligned}
		\end{equation}

		
		Combining   with \eqref{key11} and $\lambda_1\geq \cdots\geq \lambda_{n-1}>0$,  we get 
		\begin{equation}
			\label{key11-4}
			\begin{aligned}
				0\geq  \,&
				\frac{1}{2}\phi'F^{i\bar i} \left(|u_{ki}|^{2}+|u_{k\bar i}|^{2}\right) 
				+\phi'' F^{i\bar i}|(|\nabla u|^{2})_{i}|^{2}
				+\varphi'' F^{i\bar i}|(u-\underline{u})_{i}|^{2}  	
				\\ \,& 				 
				+\varphi'\mathcal{L}(u-\underline{u})
				+	
				\frac{\lambda_1^2}{	1+\lambda_1^2}
				\sum_{i=2}^n 	F^{i\bar i} \frac{|\mathfrak{g}_{i\bar 11}|^2 }{\lambda_1^2}
				- \sum_{i=2}^n
				F^{i\bar i}\frac{|\widetilde{\lambda_{1}}_{,i}|^2}{\lambda_1^2}
					\\\,&
				+\frac{\lambda_1\lambda_n}{1+\lambda_1^2} 
				F^{n\bar n}\frac{|\mathfrak{g}_{n\bar 11}|^2}{\lambda_1^2}
				-F^{1\bar 1}\frac{|\widetilde{\lambda_{1}},_1|^2}{\lambda_1^2  }  
				+2\mathfrak{Re} \Big( F^{i\bar i}\bar T^{1}_{1i}\frac{\widetilde{\lambda_{1}}_{,i}}{\lambda_1} \Big)    -C_5 \sum F^{i\bar i}.
			\end{aligned}
		\end{equation}

		 	\subsubsection*{\bf Case I}  Assume that 
		 $|\lambda_n|\leq \delta \lambda_1$
		 ($0<\delta\ll \frac{1}{2}$), where $\delta$ is   determined later. 
		 %
		 %
		 Assume in addition that $\frac{\lambda_1^2}{	1+\lambda_1^2}\geq 1-\delta$ (otherwise we are done).
		 Then
		 \begin{equation}
		 	\label{key11-5}
		 	\begin{aligned}
		 		0\geq  \,&
		 		\frac{1}{2}\phi'F^{i\bar i} \left(|u_{ki}|^{2}+|u_{k\bar i}|^{2}\right) 
		 		+\phi'' F^{i\bar i}|(|\nabla u|^{2})_{i}|^{2}
		 		+\varphi'' F^{i\bar i}|(u-\underline{u})_{i}|^{2}  
		 		\\ \,&  
		 		+\varphi'\mathcal{L}(u-\underline{u})
		 		+(1- \delta)
		 		\sum_{i=2}^n 	F^{i\bar i} \frac{|\mathfrak{g}_{i\bar 11}|^2 -|\widetilde{\lambda_{1}}_{,i}|^2}{\lambda_1^2}
		 		- \delta 
		 		F^{n\bar n}\frac{|\mathfrak{g}_{n\bar 11}|^2-|\widetilde{\lambda_{1}},_n|^2}{\lambda_1^2}
		 		\\\,&	
		 		- 2\delta \sum_{i=2}^n
		 		F^{i\bar i}\frac{|\widetilde{\lambda_{1}}_{,i}|^2}{\lambda_1^2} 	-F^{1\bar 1}\frac{|\widetilde{\lambda_{1}},_1|^2}{\lambda_1^2  }
		 		+2\mathfrak{Re} \Big( F^{i\bar i}\bar T^{1}_{1i}\frac{\widetilde{\lambda_{1}}_{,i}}{\lambda_1} \Big)    -C_5 \sum F^{i\bar i}.
		 	\end{aligned}
		 \end{equation}

		 By \eqref{Prop1-Phi-Psi}, $\phi''=2\phi'^2$.
		 Together with \eqref{key11-5} and \eqref{zhuo22}, we obtain 
		 \begin{equation}
		 	\label{key11-7}
		 	\begin{aligned}
		 		0\geq  \,&
		 		\frac{1}{2}\phi'F^{i\bar i} \left(|u_{ki}|^{2}+|u_{k\bar i}|^{2}\right) 
		 		+\varphi'\mathcal{L}(u-\underline{u})  
		 		+4\delta \phi'^2 F^{1\bar 1} |(|\nabla u|^2)_1|^2
		 		\\\,& 
		 		+(\phi''-4\delta \phi'^2)\sum_{i=2}^n F^{i\bar i}|(|\nabla u|^2)_i|^2 
		 		+(\varphi''-4\delta \varphi'^2) \sum_{i=2}^nF^{i\bar i}|(u-\underline{u})_{i}|^{2}   
		 		\\\,&
		 		+(	\varphi''	-2\varphi'^{2} )F^{1\bar 1} |(u-\underline{u})_{1}|^{2} 
		 		+2\mathfrak{Re} \Big( F^{i\bar i}\bar T^{1}_{1i}\frac{\widetilde{\lambda_{1}}_{,i}}{\lambda_1} \Big)    -C_5 \sum F^{i\bar i} 
		 		\\ \,& 
		 		+(1- \delta)
		 		\sum_{i=2}^n 	F^{i\bar i} \frac{|\mathfrak{g}_{i\bar 11}|^2 -|\widetilde{\lambda_{1}}_{,i}|^2}{\lambda_1^2}
		 		- \delta 
		 		F^{n\bar n}\frac{|\mathfrak{g}_{n\bar 11}|^2-|\widetilde{\lambda_{1}},_n|^2}{\lambda_1^2}	  
		 		\\
		 		\geq \,&
		 		\frac{1}{2}\phi'F^{i\bar i} \left(|u_{ki}|^{2}+|u_{k\bar i}|^{2}\right) 
		 		+\varphi'\mathcal{L}(u-\underline{u}) 
		 		+(\varphi''-4\delta \varphi'^2) \sum_{i=2}^n F^{i\bar i}|(u-\underline{u})_{i}|^{2}   
		 		\\ \,& 
		 		+(1- \delta)
		 		\sum_{i=2}^n 	F^{i\bar i} \frac{|\mathfrak{g}_{i\bar 11}|^2 -|\widetilde{\lambda_{1}}_{,i}|^2}{\lambda_1^2}
		 		- \delta 
		 		F^{n\bar n}\frac{|\mathfrak{g}_{n\bar 11}|^2-|\widetilde{\lambda_{1}},_n|^2}{\lambda_1^2}
		 		\\\,&	-2\varphi'^{2} K  F^{1\bar 1}
		 		+2\mathfrak{Re} \Big( F^{i\bar i}\bar T^{1}_{1i}\frac{\widetilde{\lambda_{1}}_{,i}}{\lambda_1} \Big)    -C_5 \sum F^{i\bar i}.
		 	\end{aligned}
		 \end{equation}
		 
		 Write
		 $	\mathfrak{g}_{i\bar 1 1} 
		 = 
		 \widetilde{\lambda_{1}}_{,i} +
		 \tau_{i},$
		 where
		 $\tau_i=\chi_{i\bar 11}-\chi_{1\bar 1 i}
		 +T_{i1}^lu_{l\bar 1}-(B_1^1)_i.$   Notice that 	$\tau_i=\chi_{i\bar 11}-\chi_{1\bar 1 i}-(B_1^1)_i
		 -T_{i1}^l\chi_{l\bar 1}+T_{i1}^1\lambda_1.$ 
		 A straightforward 
		 computation yields
		 \begin{equation}
		 	\begin{aligned}
		 		|\mathfrak{g}_{i\bar 1 1}|^2-|\widetilde{\lambda_{1}}_{,i}|^2 
		 		=  |\tau_i|^2 +	2\mathfrak{Re}(\widetilde{\lambda_{1}}_{,i}\bar\tau_i). 
		 	\end{aligned}
		 \end{equation} 
		 Thus
		 \begin{equation}
		 	\label{key11-8}
		 	\begin{aligned} 
		 		0	
		 		\geq \,&
		 		\frac{1}{2}\phi'F^{i\bar i} \left(|u_{ki}|^{2}+|u_{k\bar i}|^{2}\right) 
		 		+(\varphi''-4\delta \varphi'^2) 	\sum_{i=2}^n F^{i\bar i}|(u-\underline{u})_{i}|^{2}    
		 		\\\,&
		 		+\varphi'\mathcal{L}(u-\underline{u}) 
		 		-2\varphi'^{2} K  F^{1\bar 1}
		 		-C_6  F^{i\bar i} \frac{|\widetilde{\lambda_{1}}_{,i}|}{\lambda_1}     -C_7 \sum F^{i\bar i}.
		 	\end{aligned}
		 \end{equation}

		 Note that    $2\delta<1$,
		 $|u_{i\bar i}|^{2}= |\mathfrak{g}_{i\bar i}-\chi_{i\bar i}|^{2}	\geq  \frac{1}{2}|\mathfrak{g}_{i\bar i}|^{2}-|\chi_{i\bar i}|^2$, and   the elementary inequality 	
		 \begin{align*}
		 	\frac{1}{2}\varphi''\sum_{i=2}^n F^{i\bar i}|(u-\underline{u})_i|^2
		 	-C_6|\varphi'| \sum_{i=2}^n F^{i\bar i}|(u-\underline{u})_i| \geq -\frac{C_6^2 \varphi'^2}{2\varphi''} \sum_{i=2}^n F^{i\bar i}.
		 \end{align*} 
		 Combining  with \eqref{key119111-2} (with $	\epsilon = \frac{1}{2C_6}$) and \eqref{Prop1-Phi-Psi}  gives
		 \begin{equation}
		 	\label{key11-2}
		 	\begin{aligned} 
		 		0 
		 		\geq    \,&
		 		\frac{1}{32K}F^{i\bar i} \mathfrak{g}_{i\bar i}^2
		 		+\varphi'\mathcal{L}(u-\underline{u})
		 		+(\frac{1}{2}\varphi'' -4\delta \varphi'^2)
		 		\sum_{i=2}^n	F^{i\bar i}|(u-\underline{u})_{i}|^{2} 
		 		\\\,&
		 		-(2  \varphi'^2 
		 		+C_6 |\varphi'|)F^{1\bar 1}K
		 		- \Big(C_8+\frac{C_6^2  \varphi'^2}{2\varphi''} \Big) \sum F^{i\bar i}. \nonumber
		 	\end{aligned}
		 \end{equation}

		 
		 Let  $\varepsilon$ be the constant as in Lemma  \ref{lemma2-subsolution}.
		 Pick $C_{*}\gg 1$ such that
		 \begin{equation}
		 	\begin{aligned}
		 		-\frac{\varepsilon}{2}\varphi'\geq  \frac{\varepsilon C_{*}}{2(1+\sup_{M}(u-\underline{u})-\inf_{ M}(u-\underline{u}))^{2}} > 1+ C_8+ (16\delta)^{-1} C_6^2.  \nonumber
		 	\end{aligned}
		 \end{equation}
		 Fix such 
		 $C_*$ we  then find $\delta$ sufficiently small so that $4\delta \varphi'^{2} < \frac{1}{2}\varphi''$.
		 Then
		 \begin{equation}
		 	\begin{aligned}
		 		\label{key001}
		 		0  \geq  \,&
		 		\frac{1}{32K}F^{i\bar i} \mathfrak{g}_{i\bar i}^2
		 		+\varphi'\mathcal{L}(u-\underline{u})  
		 		-(2  \varphi'^2 
		 		+C_6 |\varphi'|) F^{1\bar 1}K
		 		- \Big( C_8+  \frac{C_6^2 }{16\delta}  \Big) \sum F^{i\bar i}.
		 		\nonumber
		 	\end{aligned}
		 \end{equation}
	 Together with \eqref{inequ1-subsolution0} and \eqref{inequ2-subsolution0} from Lemma  \ref{lemma2-subsolution}, we can derive  $\lambda_1\leq  CK.$
		 

		 	\subsubsection*{\bf Case  II}
	Fix the constants $C_{*}, N$ and $\delta$  as in the previous case.
	Assume $|\lambda_n|> \delta \lambda_1$. From \eqref{key11-4} we can conclude that 
		 \begin{equation}
		 	\label{key11-9}
		 	\begin{aligned}
		 		0
		 		\geq 		 \,& 
		 		\frac{1}{2}\phi'F^{i\bar i} \Big(|u_{ki}|^{2}+|u_{k\bar i}|^{2} \Big) 
		 		+\varphi'\mathcal{L}(u-\underline{u})
		 		+\phi'' F^{i\bar i}|(|\nabla u|^{2})_{i}|^{2}
		 		+\varphi'' F^{i\bar i}|(u-\underline{u})_{i}|^{2} 
		 		\\ \,& 
		 		-F^{n\bar n}\frac{|\mathfrak{g}_{n\bar 11}|^2-|\widetilde{\lambda_{1}},_n|^2}{\lambda_1^2} 
		 		+	\frac{\lambda_1^2}{1+\lambda_1^2} 
		 		\sum_{i=2}^n 	F^{i\bar i} \frac{|\mathfrak{g}_{i\bar 11}|^2-|\widetilde{\lambda_{1}}_{,i}|^2 }{\lambda_1^2}	
		 		-	\frac{1}{1+\lambda_1^2} 		\sum_{i=2}^n 	F^{i\bar i} \frac{|\widetilde{\lambda_{1}}_{,i}|^2 }{\lambda_1^2}	
		 		\\\,&
		 		-F^{n\bar n}\frac{|\widetilde{\lambda_{1}},_n|^2}{\lambda_1^2}
		 		-F^{1\bar 1}\frac{|\widetilde{\lambda_{1}},_1|^2}{\lambda_1^2  }
		 		+2\mathfrak{Re} \Big( F^{i\bar i}\bar T^{1}_{1i}\frac{\widetilde{\lambda_{1}}_{,i}}{\lambda_1} \Big)    
		 		-C_5 \sum F^{i\bar i} 	 
		 		\\
		 		\geq 
		 		\,& 
		 		\frac{1}{2}\phi'F^{i\bar i} \Big(|u_{ki}|^{2}+|u_{k\bar i}|^{2}\Big) 
		 		+\phi'' F^{i\bar i}|(|\nabla u|^{2})_{i}|^{2} 
		 		+\varphi'' F^{i\bar i}|(u-\underline{u})_{i}|^{2} 
		 		-|\varphi'|(\lambda_1+|\underline{\lambda}|) \sum F^{i\bar i}
		 		\\\,&  
		 		-2C_6 \sum F^{i\bar i} -C_9 F^{i\bar i}\frac{|\widetilde{\lambda_{1}}_{,i}|}{\lambda_1}    -C_{10} \sum F^{i\bar i} 
		 		-2\varphi'^{2} F^{n\bar n} |(u-\underline{u})_{n}|^{2} 
		 		\\\,&
		 		-2\phi'^{2} F^{n\bar n} |(|\nabla u|^{2})_{n}|^{2} 
		 		-2\varphi'^{2} F^{1\bar 1} |(u-\underline{u})_{1}|^{2}-2\phi'^{2} F^{1\bar 1} |(|\nabla u|^{2})_{1}|^{2}
		 		\\
		 		\geq 
		 		\,& 
		 		\frac{1}{2}\phi'F^{i\bar i} \big(|u_{ki}|^{2}+|u_{k\bar i}|^{2}\big) 
		 		-C_{10} F^{i\bar i}\frac{|\widetilde{\lambda_{1}}_{,i}|}{\lambda_1} 
		 		-\big(2C_6+C_{11}+ 2\varphi'^{2} K
		 		+	|\varphi'|\cdot |\underline{\lambda}|
		 		+|\varphi'|\lambda_1\big) \sum F^{i\bar i}.  \nonumber
		 	\end{aligned}
		 \end{equation}

		 Notice $\lambda_1\geq \lambda_2\geq \cdots \lambda_{n-1}\geq |\lambda_n|$. 
		 Then  $|\lambda_{i}|\leq  \frac{1}{\delta}|\lambda_{n}| \mbox{ for all } i$. 
		 Note that $F^{n\bar n} \geq  \frac{1}{n} \sum F^{i\bar i}$ and $|u_{n\bar n}|^{2}\geq 
		 \frac{1}{2}|\mathfrak{g}_{n\bar n}|^2- |\chi_{n\bar n}|^{2}\geq   \frac{\delta^2}{2} \lambda_1^{2}
		 -|\chi_{n\bar n}|^{2}$. Pick $\epsilon=\frac{1}{2C_{10}}$ in \eqref{key119111-2}, one has 
		 \begin{equation}
		 	\begin{aligned}
		 		0	
		 		\geq \,& 
		 		\frac{\delta^2 \lambda_1^2}{32nK} \sum F^{i\bar i} -\frac{1}{16K}F^{n\bar n} |\chi_{n\bar n}|^2
		 		-|\varphi'|\lambda_1 \sum F^{i\bar i}-
		 		|\varphi'|\cdot |\underline{\lambda}|\sum F^{i\bar i}
		 		\\\,&  
		 		-(2C_6 +C_{10}^2+C_{11})\sum F^{i\bar i} -C_{10} |\varphi'|\sqrt{K} \sum F^{i\bar i}   
		 		-2\varphi'^{2} K \sum F^{i\bar i}.
		 		\nonumber
		 	\end{aligned}
		 \end{equation}
		 This gives $\lambda_1\leq CK.$
		
	\end{proof}

 \bigskip




%
%

 

\end{document}